\documentclass[12pt,a4paper]{amsart}
\usepackage[top=2.5cm,bottom=2.5cm,left=2.5cm,right=2.5cm]{geometry}%\geometry{papersize={14cm,10.5cm}}
\usepackage{cases}
\usepackage{graphicx}
\usepackage{amssymb}
\usepackage{mathrsfs}
\usepackage{ulem}
\usepackage{xcolor}

\makeatletter
\@namedef{subjclassname@2020}{%
  \textup{2020} Mathematics Subject Classification}
\makeatother
\newtheorem{theorem}{Theorem}[section]
\newtheorem{corollary}[theorem]{Corollary}
\newtheorem{lemma}[theorem]{Lemma}
\newtheorem{proposition}[theorem]{Proposition}
\newtheorem{remark}{Remark}

\numberwithin{equation}{section}

\theoremstyle{remark}

\numberwithin{equation}{section}

\newcommand{\beqm}{\begin{eqnarray*}}
	\newcommand{\eqm}{\end{eqnarray*}}

\DeclareMathOperator{\dist}{dist}
\DeclareMathOperator{\Tr}{Tr}

\begin{document}

\title[ Toeplitz operators]{Trace estimates and eigenvalue decay of positive Toeplitz operators on domains with bounded intrinsic geometry}

\author{Wei Chen}
\address{Wei Chen: Department of Mathematics, Huzhou Normal University, Huzhou, Zhejiang 313000 China}
\email{chenwei0721@huznu.edu.cn}

\author{Hanxi Ouyang}
\address{Hanxi Ouyang: Department of Mathematics, Huzhou Normal University, Huzhou, Zhejiang 313000 China}
\email{1148166957@qq.com}

\author{Xiaomin Tang}
\address{Xiaomin Tang: Department of Mathematics, Huzhou Normal University, Huzhou, Zhejiang 313000 China}
\email{txm@huznu.edu.cn}
\thanks {}

\subjclass[2020]{Primary 47B35; Secondary 32A36, 47B06.}
\keywords{Toeplitz operators; Bergman spaces; bounded intrinsic geometry; trace estimate. }

\renewcommand{\subjclassname}{2020 Mathematics Subject Classification}

\begin{abstract}
In this paper, we study the asymptotic behavior of eigenvalues of positive compact Toeplitz operators on Bergman spaces
over bounded domains with bounded intrinsic geometry. For compact Toeplitz operators $T_\mu$ induced by positive
Borel measures $\mu$, we characterize the decay of the eigenvalue sequence $\{\lambda_m(T_\mu)\}_{m\ge1}$ in
terms of the decreasing rearrangements of local masses and sampled Berezin transforms. We also establish estimates for the trace of $h(T_\mu)$ for suitable convex and concave functions $h$. Moreover, we compare finite partial sums of powers of the eigenvalues of $T_\mu$ with the corresponding sums for the rearranged local masses and sampled Berezin transforms. As a consequence, we obtain Schatten class criteria for $T_\mu$.
\end{abstract}
\maketitle

\section{Introduction}

The spectral properties of Toeplitz operators associated with positive measures are closely related to the distribution of
the measures and the geometry of the underlying domains. In particular, the boundedness and compactness of such operators
on Bergman spaces can be characterized in terms of Carleson and vanishing Carleson measures, respectively. On the unit disk, Hastings~\cite{Hastings} established a geometric criterion for Carleson measures on the unweighted Bergman space in terms of Carleson squares. Seip~\cite{Seip} characterized Carleson measures for a class of small Bergman spaces.
For large weighted Bergman spaces, Arroussi, Park and Pau~\cite{ArroussiParkPau} obtained necessary and sufficient conditions for the boundedness and compactness of positive Toeplitz operators in terms of local averages of the defining measure. Using Carleson measures and the Berezin transform, Pel\'aez, R\"atty\"a and Sierra~\cite{PelaezRattyaSierra}
gave criteria for the boundedness and compactness of Toeplitz operators between Bergman spaces induced by
regular weights. In several complex variables, Abate and Saracco~\cite{AbateSaracco} established a geometric characterization of Carleson measures on bounded strongly pseudoconvex domains. Subsequently, Abate, Raissy and Saracco~\cite{AbateRaissySaracco} studied the mapping properties of Toeplitz operators on strongly
pseudoconvex domains by means of Carleson measures. Further results for weighted Bergman spaces were obtained by Abate,
Mongodi and Raissy~\cite{AbateMongodiRaissy}.

The Schatten class membership of positive Toeplitz operators has also been extensively studied. Luecking~\cite{Luecking} established fundamental trace ideal criteria for positive Toeplitz operators on weighted Bergman spaces of the unit disk.
These results were subsequently extended to Bergman spaces with exponential type weights by Lin and Rochberg~\cite{LinRochberg} and to small Bergman spaces by Pel\'aez and R\"atty\"a~\cite{PelaezRattya}. In the case of the unit ball, Zhu~\cite{ZhuBall} characterized Schatten class membership of positive Toeplitz operators on weighted Bergman spaces in terms of local averages and, for certain values of $p$, the Berezin transform. Later, Pau~\cite{Pau} obtained a characterization valid for all $p>0$ by using a modified Berezin transform. For related results on Fock and Fock-type spaces, we refer the reader to \cite{IsralowitzZhu,SeipYoussfi,WangTuHu,ZengHuWang} and the references therein.
More recently, Xiao, Yang and Yuan~\cite{XiaoYangYuan} gave geometric characterizations of the boundedness, compactness and Schatten class membership of positive Toeplitz operators on smoothly bounded convex domains of finite type in $\mathbb C^n$.

Beyond Schatten class membership, a more precise problem is to characterize the decay of individual eigenvalues by geometric conditions on the defining measure. This problem was investigated by El-Fallah et al.~\cite{ElFallahEtAl} and subsequently by El-Fallah and El Ibbaoui~\cite{Trace} for Toeplitz operators on spaces of holomorphic functions of one complex variable. Let $\rho$ be a positive increasing function on $[1,+\infty)$ such that $\rho(t)/t^a$ is decreasing for some $a>0$. El-Fallah and El Ibbaoui \cite[Theorem A]{Trace} gave a necessary and sufficient condition on $\mu$, in terms of the decreasing rearrangement of its local averages, for
$$
\lambda_m(T_\mu)\asymp\frac{1}{\rho(m)}\qquad\text{as }m\to+\infty.
$$
Under additional assumptions, they also obtained characterizations in terms of the Berezin transform of $\mu$. Their proofs are based on trace estimates for convex and concave functions. Related questions concerning the singular values of Hankel operators were studied by Bourass et al.~\cite{BourassEtAl} and Fan et al.~\cite{FanEtAl}. More recently, Huang, Wang and Zeng~\cite{HWZ} obtained singular value estimates for Toeplitz and Hankel operators on Fock-type spaces in
several complex variables.

It is natural to ask whether similar estimates hold for Toeplitz operators on Bergman spaces over domains in several complex variables. In this paper, we consider bounded domains with bounded intrinsic geometry as introduced by Zimmer~\cite{Zimmer2}. Our aim is to characterize the decay of the eigenvalues of positive compact Toeplitz
operators in terms of the decreasing rearrangements of local masses and of the values of the Berezin transform at lattice points. To this end, we establish trace estimates for convex and concave functions and compare finite partial sums of powers of the eigenvalues with the corresponding sums for these two rearrangements. Following Zimmer~\cite{Zimmer2}, we say that a bounded domain $\Omega\subset\mathbb C^n$ has bounded intrinsic geometry if it admits a complete K\"ahler metric $g$ with the following properties.
\begin{enumerate}
\item[\textup{(i)}] The sectional curvature of $g$ is uniformly bounded
and the injectivity radius of $g$ is positive.
\item[\textup{(ii)}] There exists a $C^2$ plurisubharmonic function
$\lambda:\Omega\to\mathbb R$ such that its Levi form
$\mathcal L(\lambda)$ is uniformly comparable to $g$ and
$\|\partial\lambda\|_g$ is uniformly bounded on $\Omega$.
\end{enumerate}
The notion of bounded intrinsic geometry is invariant under biholomorphic mappings. This class includes strongly pseudoconvex domains, pseudoconvex domains of finite type in $\mathbb C^2$, and Kobayashi hyperbolic convex domains or, more generally, Kobayashi hyperbolic $\mathbb C$-convex domains. Other examples include bounded homogeneous domains, simply connected domains admitting complete K\"ahler metrics with pinched negative sectional curvature, and the images of Teichm\"uller spaces under Bers embeddings. Moreover, every domain with bounded intrinsic geometry is pseudoconvex.
We refer the reader to \cite{Zimmer2} for further details.\par

Let $dv$ denote Lebesgue volume measure on $\Omega$. For a positive Borel measure $\mu$ on $\Omega$, let $L^2(\mu)$ denote the space of $\mu$-measurable functions $f$ on $\Omega$ such that
$$
\|f\|_{L^2(\mu)}^2=\int_\Omega |f(z)|^2\,d\mu(z)<+\infty.
$$
The Bergman space $A^2(\Omega)$ is the closed subspace of $L^2(\Omega,dv)$ consisting of holomorphic functions on $\Omega$. It is equipped with the inner product
$$
\langle f,g\rangle=\int_\Omega f(z)\overline{g(z)}\,dv(z),\qquad f,g\in A^2(\Omega).
$$
We denote the Bergman kernel and the Bergman metric of $\Omega$ by $K_\Omega$ and $g_\Omega$, respectively.

For a compact operator $T$ on $A^2(\Omega)$, let $\{s_k(T)\}_{k\ge1}$ denote its singular values, that is, the eigenvalues of $|T|=(T^*T)^{1/2}$ arranged in decreasing order and counted with multiplicity. If $T$ is positive, we write $\lambda_k(T)=s_k(T)$. For $p>0$, the Schatten class $S_p$ consists of all compact operators $T$ on $A^2(\Omega)$ for which
$$
\|T\|_{S_p}:=\left(\sum_{k\ge1}s_k(T)^p\right)^{1/p}<+\infty.
$$

Let $\mu$ be a positive Borel measure on $\Omega$ such that the natural map from $A^2(\Omega)$ into $L^2(\mu)$ is bounded.
The Toeplitz operator $T_\mu$ associated with $\mu$ is defined by
$$
T_\mu f(z)=\int_\Omega K_\Omega(z,w)f(w)\,d\mu(w),\qquad f\in A^2(\Omega),\quad z\in\Omega.
$$
Then $T_\mu$ is a bounded positive operator on $A^2(\Omega)$ and satisfies
$$
\langle T_\mu f,g\rangle=\int_\Omega f\overline g\,d\mu,
\qquad f,g\in A^2(\Omega).
$$

Fix a sufficiently small radius $r>0$ and an $r$-lattice $\{z_j\}_{j\ge1}$ for the Bergman distance as in Lemma~\ref{lattice}. Write $B_\Omega(z,r)$ for the Bergman ball centered at $z$ with radius $r$, and set
$$
D_j=B_\Omega(z_j,r),\qquad D_j^*=B_\Omega(z_j,2r),\qquad
b_j(\mu)=\int_{D_j}K_\Omega(w,w)\,d\mu(w).
$$
For finite positive measures $\mu$, it follows from \cite{CCW2} that $T_\mu$ is bounded if and only if $\sup_{j\ge1}b_j(\mu)<+\infty$, and compact if and only if $b_j(\mu)\to0$ as $j\to+\infty$. When $T_\mu$ is compact, we denote by $\{a_j(\mu)\}_{j\ge1}$ the decreasing rearrangement of $\{b_j(\mu)\}_{j\ge1}$. Our first result characterizes the decay of the eigenvalues of $T_\mu$ in terms of these local masses.

\begin{theorem}\label{ou}
Let $\rho:[1,+\infty)\to(0,+\infty)$ be an increasing function such that $\rho(t)/t^a$ is decreasing for some $a>0$. Suppose that $\mu$ is a positive Borel measure on $\Omega$ such that $T_\mu$ is compact on $A^2(\Omega)$. Then
\begin{enumerate}
\item[\textup{(1)}]
$\lambda_m(T_\mu)=O(\rho(m)^{-1})$ if and only if
$a_m(\mu)=O(\rho(m)^{-1})$.
\item[\textup{(2)}]
$\lambda_m(T_\mu)=o(\rho(m)^{-1})$ if and only if
$a_m(\mu)=o(\rho(m)^{-1})$.
\item[\textup{(3)}]
$\lambda_m(T_\mu)\asymp\rho(m)^{-1}$ if and only if
$a_m(\mu)\asymp\rho(m)^{-1}$.
\end{enumerate}
\end{theorem}

In particular, Theorem~\ref{ou} applies to $\rho(t)=t^\delta$ for every $\delta>0$. We next consider the same problem for the Berezin transform of $\mu$. Let
$$
k_z(w)=\frac{K_\Omega(w,z)}{\sqrt{K_\Omega(z,z)}}
$$
be the normalized reproducing kernel at $z$. The Berezin transform of $T_\mu$ is given by
$$
\widetilde\mu(z)=\langle T_\mu k_z,k_z\rangle
=\int_\Omega |k_z(w)|^2\,d\mu(w),\qquad z\in\Omega.
$$
If $T_\mu$ is compact, then $\widetilde\mu(z_j)\to0$ as $j\to+\infty$. Let $\{\beta_j(\mu)\}_{j\ge1}$ be the decreasing rearrangement of $\{\widetilde\mu(z_j)\}_{j\ge1}$.

\begin{theorem}\label{ou2}
Let $\mu$ be a positive Borel measure on $\Omega$ such that $T_\mu$ is compact on $A^2(\Omega)$. Let $\rho:[1,+\infty)\to(0,+\infty)$ be increasing, and suppose that $\rho(t)/t^\gamma$ is decreasing for some $\gamma\in(0,1)$. Then
\begin{enumerate}
\item[\textup{(1)}]
$\lambda_m(T_\mu)=O(\rho(m)^{-1})$ if and only if
$\beta_m(\mu)=O(\rho(m)^{-1})$.
\item[\textup{(2)}]
$\lambda_m(T_\mu)=o(\rho(m)^{-1})$ if and only if
$\beta_m(\mu)=o(\rho(m)^{-1})$.
\item[\textup{(3)}]
$\lambda_m(T_\mu)\asymp\rho(m)^{-1}$ if and only if
$\beta_m(\mu)\asymp\rho(m)^{-1}$.
\end{enumerate}
\end{theorem}

For $\rho(t)=t^\delta$, Theorem~\ref{ou2} applies whenever $0<\delta<1$. To treat larger values of $\delta$, we introduce
a summability condition following El-Fallah and El Ibbaoui~\cite{Trace}. For each $i\ge1$, let $d\nu_i=\mathbf1_{D_i^*}\,dv$ and set
$$
Q_i(z)=\widetilde{\nu_i}(z)=\int_{D_i^*}|k_z(w)|^2\,dv(w),\qquad z\in\Omega.
$$
For $p>0$, define
$$
\mathcal C_p=\sup_{i\ge1}\sum_{j\ge1}Q_i(z_j)^p.
$$
As we shall see in Theorem~\ref{berezin-concave}, for $0<p<1$ the condition $\mathcal C_p<+\infty$ is necessary and sufficient for the two-sided trace estimates for the class of concave functions considered there. Under this condition, we obtain the following result.

\begin{theorem}\label{ou1}
Let $p\in(0,1)$ be such that $\mathcal C_p<\infty$, and let $\mu$ be a positive Borel measure on $\Omega$ such that $T_\mu$ is compact on $A^2(\Omega)$. Suppose that $\rho:[1,+\infty)\to(0,+\infty)$ is an increasing function such that $\rho(t)/t^\beta$ is decreasing for some $\beta\in(0,1/p)$. Then
\begin{enumerate}
\item[\textup{(1)}]
$\lambda_m(T_\mu)=O(\rho(m)^{-1})$ if and only if
$\beta_m(\mu)=O(\rho(m)^{-1})$.
\item[\textup{(2)}]
$\lambda_m(T_\mu)=o(\rho(m)^{-1})$ if and only if
$\beta_m(\mu)=o(\rho(m)^{-1})$.
\item[\textup{(3)}]
$\lambda_m(T_\mu)\asymp\rho(m)^{-1}$ if and only if
$\beta_m(\mu)\asymp\rho(m)^{-1}$.
\end{enumerate}
\end{theorem}

In the one-dimensional weighted setting, El-Fallah and El Ibbaoui \cite[Theorems C and 5.4]{Trace} also assumed that $\rho(t)/t^\alpha$ is increasing for some $\alpha>1$. Theorem \ref{ou1} does not require this lower growth condition. The key estimate in the proof of Theorem~\ref{ou1} is the comparison
$$
\sum_{j=1}^m\lambda_j(T_\mu)^p\asymp\sum_{j=1}^m\beta_j(\mu)^p,\qquad m\ge1,
$$
with constants independent of $m$ and $\mu$. Since $\beta p<1$, the upper growth condition on $\rho$ gives
$\sum_{j=1}^m\rho(j)^{-p}\asymp m\rho(m)^{-p}$. We then use the monotonicity of the two sequences to pass from
partial sums to individual terms. In particular, Theorem~\ref{ou1} applies to $\rho(t)=t^\delta$ for every $0<\delta<1/p$, including $\delta=1$.

The extension from one to several complex variables requires a different approach to the local spectral estimates. In
\cite[Lemma 4.3]{Trace}, El-Fallah and El Ibbaoui used a method due to Lin and Rochberg~\cite[Theorem 3.8]{LinRochberg}.
As pointed out by Huang, Wang and Zeng~\cite{HWZ}, this method relies on multiplication and division by $z-a$ and cannot be applied directly in several complex variables. Indeed, in one variable, if a holomorphic function $f$ vanishes at $a$, then $f(z)/(z-a)$ extends holomorphically across $a$. In several variables, a holomorphic function vanishing at
$a$ need not be divisible by any of the coordinate functions $z_j-a_j$. Another difficulty concerns the geometry of Bergman balls. In the Fock-type spaces considered in \cite{HWZ}, the Bergman metric has different scales in different complex directions, and Bergman balls can be compared with suitable Euclidean ellipsoids. For general domains with bounded intrinsic geometry, we do not assume such an explicit description of Bergman balls. We work with the local masses $b_j(\mu)$ and use the uniform holomorphic coordinates provided by Zimmer~\cite{Zimmer}. These coordinates allow us to estimate the eigenvalues of $L_j=T_{\mathbf1_{D_j^*}\,dv}$ in terms of the restriction operator
$$
R_q:A^2(\mathbb B_n)\longrightarrow A^2(q\mathbb B_n),\qquad R_qF=F|_{q\mathbb B_n},
$$
where $0<q<1$ is independent of $j$. More precisely, we show that $\lambda_k(L_j)\le\lambda_k(R_q^*R_q)$ for all $j,k\ge1$. The monomials of total degree $\ell$ span the eigenspace of $R_q^*R_q$ corresponding to $q^{2(\ell+n)}$. Since the number of monomials of degree at most $\ell$ is $\binom{\ell+n}{n}$, we obtain
$$
\lambda_k(L_j)\le e^{-ck^{1/n}},\qquad j,k\ge1,
$$
and
$$
\operatorname{Tr}(L_j^p)\le Cp^{-n},\qquad j\ge1,\quad 0<p\le1,
$$
where $c,C>0$ are independent of $j$, $k$ and $p$. Together with the local domination and truncation arguments, these
estimates lead to the trace and partial-sum inequalities used in the proofs of our main results.

The paper is organized as follows. In Section~2, we recall some geometric properties of domains with bounded intrinsic geometry and establish the local domination, truncation and spectral estimates. In Section~3, we prove the trace and partial-sum inequalities, deduce Theorems~\ref{ou}--\ref{ou1} and obtain Schatten class criteria. Throughout the paper, increasing and decreasing are understood in the non-strict sense. The letter $C$ denotes a positive constant that may change from line to line and is independent of the functions under consideration. For two nonnegative quantities $A$ and $B$, we write $A\lesssim B$ if $A\le CB$ for some constant $C>0$. We write $A\asymp B$ if $C^{-1}A\le B\le CA$ for some constant $C>0$.

\section{Preliminaries}
\subsection{Geometric properties of $\Omega$}
For a real-valued function $f\in C^2(\Omega)$, its Levi form is defined by
$$
\mathcal L(f)=\sum_{j,k=1}^n\frac{\partial^2f}{\partial z_j\partial\overline z_k}
\,dz_j\otimes d\overline z_k,
$$
where $\otimes$ denotes the tensor product of 1-forms. Thus, $f$ is plurisubharmonic precisely when $\mathcal{L}(f)\geq0$. For a $1$-form $\alpha$ and a Hermitian pseudo-metric $h$, the pointwise norm is defined as
$$
\|\alpha_z\|_h=\sup\{|\alpha_z(X)|:X\in{\mathbb{C}}^n,\ h_z(X,X)\le1\}.
$$
A $C^2$-smooth plurisubharmonic function $\lambda:\Omega\rightarrow\mathbb R$ is said to have self-bounded gradient if $\|\partial\lambda\|_{\mathcal L(\lambda)}$ is bounded on $\Omega$. By \cite[Theorem 3.2]{Zimmer}, the Bergman metric
$$
g_\Omega=\mathcal L\big(\log K_\Omega(z,z)\big)
$$
is complete, has uniformly bounded sectional curvature and positive injectivity radius. We denote by $\dist_\Omega$ the distance induced by $g_\Omega$ and by
$$
B_\Omega(w,r)=\{z\in\Omega:\dist_\Omega(z,w)<r\}
$$
the Bergman ball centered at $w$ with radius $r$. Recall that the normalized reproducing kernel is given by
$$
k_w(z)=\frac{K_\Omega(z,w)}{\sqrt{K_\Omega(w,w)}}.
$$
Since $\Omega$ is bounded, $1\in A^2(\Omega)$ and hence $K_\Omega(w,w)>0$ for every $w\in\Omega$. By the reproducing property, we have
$$
\|k_w\|_{A^2(\Omega)}=1,\qquad\langle f,k_w\rangle=\frac{f(w)}{\sqrt{K_\Omega(w,w)}},\qquad f\in A^2(\Omega).
$$
For a positive Borel measure $\mu$ on $\Omega$ and $r>0$, set
\begin{equation}\label{density}
\overline\mu_r(z)=\int_{B_\Omega(z,r)}K_\Omega(w,w)\,d\mu(w),\qquad z\in\Omega.
\end{equation}
We first recall the following result of Zimmer on uniform holomorphic coordinates.
\begin{lemma}[{\cite[Theorem 3.6 and Remark 3.7]{Zimmer}}]
\label{charts}
There exists a constant $L>1$ such that, for every $a\in\Omega$, there is a holomorphic embedding $\Phi_a:\mathbb B_n\to\Omega$ with $\Phi_a(0)=a$ satisfying
\begin{equation}\label{chartmetric}
L^{-2}g_{\rm Euc}\le\Phi_a^*g_\Omega\le L^2g_{\rm Euc}
\end{equation}
on $\mathbb B_n$. Moreover,
$$
L^{-1}|u-v|\le\dist_\Omega(\Phi_a(u),\Phi_a(v))\le L|u-v|,\qquad u,v\in\mathbb B_n.
$$
In particular, for every $0<t<L^{-1}$,
\begin{equation}\label{inclusions}
B_\Omega(a,t/L)\subset\Phi_a(t\mathbb B_n)\subset B_\Omega(a,Lt).
\end{equation}
\end{lemma}

For each $a\in\Omega$, let $J_a=\det_{\mathbb C}\Phi_a'$ denote the complex Jacobian determinant of $\Phi_a$ and set
$$
\beta_a(u,v)=K_\Omega(\Phi_a(u),\Phi_a(v))J_a(u)\overline{J_a(v)},\qquad u,v\in\mathbb B_n.
$$
The following estimate is also due to Zimmer.

\begin{lemma}[{\cite[Theorem 3.8]{Zimmer}}]
\label{coordinatekernel}
There exists a constant $C_B>1$ such that
\begin{equation}\label{beta}
C_B^{-1}\le\beta_a(u,u)\le C_B,\qquad a\in\Omega,\quad u\in\mathbb B_n.
\end{equation}
\end{lemma}

We shall also need the following local estimates for the Bergman kernel and holomorphic functions.

\begin{lemma}[{\cite[Lemma 2.1]{CCW}}]\label{near-diagonal}
There exist constants $r_0>0$ and $C_K>1$ such that, for $z\in{B_\Omega}(w,r_0)$,
\begin{equation}\label{kernellower}
 \frac{1}{C_K}{K_\Omega}(z,z){K_\Omega}(w,w)\leq|{K_\Omega}(z,w)|^2\leq C_K{K_\Omega}(z,z){K_\Omega}(w,w).
\end{equation}
Moreover, let $L$ be the constant given in Lemma \ref{charts}. For every $0<r<L$, there is a constant $C_r>0$, depending on $r$, such that
\begin{equation}\label{mean}
|f(z)|^2\le C_r{K_\Omega}(z,z)\int_{{B_\Omega}(z,r)}|f(w)|^2{\,d} v(w),\qquad z\in\Omega,\qquad f\in A^2(\Omega).
\end{equation}
\end{lemma}

As a consequence of Lemmas~\ref{charts} and \ref{coordinatekernel}, we obtain the following estimate for the measure $K_\Omega(z,z)\,dv(z)$ of small Bergman balls.

\begin{lemma}\label{ballvolume}
Let $L$ be the constant in Lemma~\ref{charts}. There exist constants $c_\Omega,C_\Omega>0$, depending only on the geometry of $\Omega$, such that
\begin{equation}\label{ballmass}
c_\Omega t^{2n}\le\int_{B_\Omega(a,t)}K_\Omega(z,z)\,dv(z)\le C_\Omega t^{2n}
\end{equation}
for all $a\in\Omega$ and $0<t<L^{-2}$.
\end{lemma}

\begin{proof}
Fix $a\in\Omega$ and $0<t<L^{-2}$. Since $t/L< L^{-1}$ and $Lt< L^{-1}$ , it follows from \eqref{inclusions} that
$$
\Phi_a((t/L)\mathbb B_n)\subset B_\Omega(a,t)\subset\Phi_a((Lt)\mathbb B_n).
$$
In particular,
$B_\Omega(a,t)\subset\Phi_a(\mathbb B_n)$.
Set
$$
E_{a,t}=\Phi_a^{-1}(B_\Omega(a,t)).
$$
Since $\Phi_a$ is injective, we have
$$
(t/L)\mathbb B_n\subset E_{a,t}\subset(Lt)\mathbb B_n.
$$
Hence, it implies
\begin{equation}\label{volume-E}
L^{-2n}t^{2n}v(\mathbb B_n)
\le v(E_{a,t})
\le L^{2n}t^{2n}v(\mathbb B_n).
\end{equation}
Since the real Jacobian determinant of $\Phi_a$ is $|J_a|^2$, by a change of variables, we obtain
\begin{equation}\label{cw161}
\begin{split}
\int_{B_\Omega(a,t)}K_\Omega(z,z)\,dv(z)&=\int_{E_{a,t}}K_\Omega(\Phi_a(u),\Phi_a(u))|J_a(u)|^2\,dv(u)\\
&=\int_{E_{a,t}}\beta_a(u,u)\,dv(u).
\end{split}
\end{equation}
By Lemma~\ref{coordinatekernel}, we have
$$
C_B^{-1}v(E_{a,t})
\le\int_{E_{a,t}}\beta_a(u,u)\,dv(u)
\le C_Bv(E_{a,t}).
$$
Combining this with \eqref{volume-E} and \eqref{cw161}, we obtain \eqref{ballmass} with
$$
c_\Omega=C_B^{-1}L^{-2n}v(\mathbb B_n),
\qquad
C_\Omega=C_BL^{2n}v(\mathbb B_n).
$$
This completes the proof.
\end{proof}
We shall use the following covering lemma for $\Omega$, which plays an important role in the proof of main results.
\begin{lemma}[{\cite[Lemma 2.5]{CCW}}]\label{lattice}
For every $r>0$, there exists a sequence of distinct points $\{z_j\}_{j\ge1}\subset\Omega$ with the following
properties:
\begin{enumerate}
\item[\textup{(1)}] $\displaystyle\Omega=\bigcup_{j\ge1}B_\Omega(z_j,r)$;

\item[\textup{(2)}]$B_\Omega(z_j,r/2)\cap B_\Omega(z_k,r/2)=\varnothing$ whenever $j\ne k$;

\item[\textup{(3)}] There exists a positive integer $N$, depending only on $r$ and $\Omega$, such that
$$
\sum_{j\ge1}\mathbf1_{B_\Omega(z_j,2r)}\le N.
$$
Moreover, each ball $B_\Omega(z_j,2r)$ meets at most $N$ of the balls $B_\Omega(z_k,2r)$.
\end{enumerate}
Such a sequence $\{z_j\}_{j\ge1}$ is called an $r$-lattice in $\Omega$.
\end{lemma}

\subsection{Local estimates and spectral inequalities}
In the following, we fix
$$
0<r<\min\left\{\frac{r_0}{5},\frac{1}{4L^2}\right\},
$$
where $L$ and $r_0$ are the constants in Lemmas~\ref{charts} and~\ref{near-diagonal}, respectively. For an $r$-lattice $\{z_j\}_{j\geq1}$ as in Lemma \ref{lattice}, set
\begin{equation}\label{balls}
D_j={B_\Omega}(z_j,r),\quad D_j^*={B_\Omega}(z_j,2r),\quad b_j(\mu)=\overline\mu_r(z_j).
\end{equation}
The following lemma characterizes the boundedness and compactness of positive Toeplitz operators in terms of the local masses $b_j(\mu)$.
\begin{lemma}[{\cite{CCW2}}]\label{boundedness}
Let $\mu$ be a finite positive Borel measure on $\Omega$. Then
\begin{enumerate}
\item[\textup{(1)}] $T_\mu$ is bounded on $A^2(\Omega)$ if and only if $\sup_jb_j(\mu)<+\infty$.
\item[\textup{(2)}] $T_\mu$ is compact on $A^2(\Omega)$ if and only if $b_j(\mu)\to0$ as $j\to+\infty.$
\end{enumerate}
\end{lemma}

The following local estimate will be used repeatedly in the sequel.

\begin{lemma}\label{local-domination}
Let $\mu$ be a finite positive Borel measure on $\Omega$. Then for any $j\geq1$ and $f\in A^2(\Omega)$, we have
\begin{equation}\label{localembedding}
\int_{D_j}|f(z)|^2{\,d}\mu(z)
\le C_rb_j(\mu)\int_{D_j^*}|f(w)|^2{\,d} v(w),
\end{equation}
where $C_r$ is  the constant in Lemma~\ref{near-diagonal}.
\end{lemma}
\begin{proof}
Fix $j$ and $f\in A^2(\Omega)$. If $z\in D_j$ and
$w\in B_\Omega(z,r)$, the triangle inequality gives
$$
\operatorname{dist}_\Omega(z_j,w)\le\operatorname{dist}_\Omega(z_j,z)+\operatorname{dist}_\Omega(z,w)<2r,
$$
where $z_j$ is the center of the Bergman ball $D_j$. This implies
$$
B_\Omega(z,r)\subset D_j^*,\qquad z\in D_j.
$$
By Lemma~\ref{near-diagonal}, we obtain
$$
|f(z)|^2\le C_r K_\Omega(z,z)\int_{B_\Omega(z,r)}|f(w)|^2\,dv(w)\le C_r K_\Omega(z,z)\int_{D_j^*}|f(w)|^2\,dv(w),\qquad z\in D_j,
$$
where $C_r$ is the constant in  Lemma~\ref{near-diagonal}. Integrating both sides over $D_j$ with respect to $\mu$, we obtain
\begin{align*}
\int_{D_j}|f(z)|^2\,d\mu(z)&\le C_r\left(\int_{D_j}K_\Omega(z,z)\,d\mu(z)\right)\left(\int_{D_j^*}|f(w)|^2\,dv(w)\right)\\
&=C_r b_j(\mu)\int_{D_j^*}|f(w)|^2\,dv(w).
\end{align*}
This completes the proof.
\end{proof}

We now recall some basic properties of compact operators that will be used in the sequel. Let $H_0,H_1,H_2$ and $H_3$ be separable complex Hilbert spaces, and let $T:H_1\to H_2$ be a compact operator. By the singular value decomposition, there exist
orthonormal systems $\{u_k\}$ in $H_1$ and $\{v_k\}$ in $H_2$ such that
$$
Tf=\sum_{k} s_k(T)\langle f,u_k\rangle v_k,\qquad f\in H_1.
$$
The singular values of $T$ also satisfy
$$
s_k(T)=\inf\left\{\|T-R\|:R:H_1\to H_2 \text{ is bounded and }\operatorname{rank}R<k\right\}.
$$
In particular, for any bounded operators $X:H_2\to H_3$ and $Y:H_0\to H_1$, we have
$$
s_k(XT)\le\|X\|s_k(T),\qquad s_k(TY)\le\|Y\|s_k(T).
$$
This is known as the ideal property of singular values. We next recall the min--max principle and some related
inequalities for positive compact operators.

\begin{lemma}\label{spectral-order}
Let $A$ and $R$ be positive compact operators on a complex Hilbert space $H$, and let $B$ be a positive bounded operator on $H$. Then the following assertions hold:
\begin{enumerate}
\item[\textup{(1)}] For $1\le k\le\dim H$,
$$
\lambda_k(A) =\inf_{\dim E=k-1} \sup_{\substack{f\perp E\\ \|f\|_{H}=1}} \langle Af,f\rangle.
$$

\item[\textup{(2)}] If $B\le A$, then $B$ is compact and
$$
\lambda_k(B)\le\lambda_k(A),\qquad k\ge1.
$$

\item[\textup{(3)}] For every $k\ge1$,
$$
\lambda_k(A+R)\le\lambda_k(A)+\|R\|.
$$
\end{enumerate}
\end{lemma}

\begin{proof}
Assertion~\textup{(1)} is the classical min--max principle, while \textup{(2)} follows from
\cite[Lemma 2.1]{Trace}.
Since
$$
\langle(A+R)f,f\rangle\le\langle Af,f\rangle+\|R\|
$$
for every unit vector $f\in H$, assertion~\textup{(3)} follows immediately from \textup{(1)}.
\end{proof}

Let $A$ be a positive compact operator on a separable complex Hilbert space $H$. By the spectral decomposition theorem,
there exists an orthonormal basis $\{e_k\}$ of $H$ consisting of eigenvectors of $A$ such that
$$
Af=\sum_k\lambda_k\langle f,e_k\rangle e_k,\qquad f\in H,
$$
where $Ae_k=\lambda_ke_k$ and $\lambda_k\ge0$. For an increasing function $h:[0,+\infty)\to[0,+\infty)$ with $h(0)=0$,
we define
$$
h(A)f=\sum_k h(\lambda_k)\langle f,e_k\rangle e_k, \qquad f\in H.
$$
Then $h(A)$ is a positive bounded operator and
\begin{equation}\label{functional}
\Tr h(A)=\sum_k h(\lambda_k)=\sum_{k\ge1}h(\lambda_k(A)).
\end{equation}
Moreover, if $h$ is continuous at $0$, then $h(A)$ is compact. We shall need the following trace inequalities for convex and concave functions.

\begin{lemma}[{\cite[Lemma 2.2]{Trace}}]
\label{trace-inequalities}
Let $\{A_j\}_{j\ge1}$ be a sequence of positive compact operators on a Hilbert space $H$ such that $A=\sum_{j\ge1}A_j$ converges in the operator norm. Let $h:[0,+\infty)\to[0,+\infty)$ be an increasing function with $h(0)=0$. Then the following assertions hold:
\begin{enumerate}
\item[\textup{(1)}]
If $h$ is convex, then
$$
\Tr h(A)\ge\sum_{j\ge1}\Tr h(A_j);
$$

\item[\textup{(2)}]
If $h$ is concave, then
$$
\Tr h(A)\le\sum_{j\ge1}\Tr h(A_j).
$$
\end{enumerate}
\end{lemma}

\begin{lemma}[{\cite[Lemma 2.3]{Trace}}]\label{weak-majorization}
Let $p\ge1$, and let $\{x_j\}_{j\geq1}$ and $\{y_j\}_{j\geq1}$ be two decreasing sequences of nonnegative real numbers such that
$$
\sum_{j=1}^\ell x_j^{1/p}\le\sum_{j=1}^\ell y_j^{1/p},\qquad \ell\geq1.
$$
Then every nonnegative increasing function $\Phi$ on $[0,+\infty)$ for which $t\mapsto\Phi(t^p)$ is convex satisfies
$$
\sum_{j=1}^\ell\Phi(x_j)\le\sum_{j=1}^\ell\Phi(y_j),
\qquad \ell\geq 1.
$$
\end{lemma}

Let $\{a_j(\mu)\}$ be the decreasing rearrangement of $\{b_j(\mu)\}$ and denote the corresponding lattice balls and their enlargements by $D_j(\mu)$ and $D^*_j(\mu)$, respectively, so that
\begin{equation}\label{rearrangement}
a_j(\mu):=\int_{D_j(\mu)}K_\Omega(z,z)\,d\mu(z).
\end{equation}

\begin{lemma}\label{truncation}
Let $\mu$ be a positive Borel measure on $\Omega$ such that $T_\mu$ is compact on $A^2(\Omega)$. For each integer $m\geq1$, set
$$
\mu_m=\mu\bigg|_{\bigcup_{j=1}^m D_j(\mu)},\qquad
d\nu_m=\sum_{j=1}^m a_j(\mu)\mathbf1_{D_j^*(\mu)}\,dv,
\qquad
d\nu=\sum_{j\ge1}a_j(\mu)\mathbf1_{D_j^*(\mu)}\,dv.
$$
With $C_r$ as in Lemma~\ref{near-diagonal} and $N$ as in Lemma~\ref{lattice}, the following assertions hold:
\begin{enumerate}
\item[\textup{(1)}] $T_{\mu_m}$, $T_{\nu_m}$ and $T_\nu$ are compact;
\item[\textup{(2)}] $T_{\mu_m}\le C_rT_{\nu_m}$ and $T_\mu\le C_rT_\nu$;
\item[\textup{(3)}] $\|T_\mu\|\le C_rN a_1(\mu)$;
\item[\textup{(4)}] $\lambda_k(T_{\mu_m})\le C_r\lambda_k(T_{\nu_m})$ for $k\ge1$;
\item[\textup{(5)}] For every $k\ge1$,
\begin{equation}\label{trunceigen}
\lambda_k(T_{\mu_m})\le\lambda_k(T_\mu)
\le\lambda_k(T_{\mu_m})+C_rN a_{m+1}(\mu).
\end{equation}
\end{enumerate}
\end{lemma}
\begin{proof}
(1) Since $T_\mu$ is compact and $\Omega$ is bounded, we have
$$
\mu(\Omega)=\langle T_\mu 1,1\rangle\le \|T_\mu\|\,v(\Omega)<+\infty.
$$
Hence, $\mu$ and $\mu_m$ are finite positive measures. Also, the compactness of $T_\mu$ implies $a_j(\mu)\to 0.$
By Lemma~\ref{lattice}, we obtain
\begin{equation}\label{cw21}
0\le\sum_{j=1}^m a_j(\mu)\mathbf1_{D_j^*(\mu)}\le\sum_{j\ge1}a_j(\mu)\mathbf1_{D_j^*(\mu)}\le Na_1(\mu).
\end{equation}
This implies that $\nu_m$ and $\nu$ are finite positive measures.
For $J\ge1$, set
$$
F_J=\left\{\ell:D_\ell\cap D_j^*(\mu)\ne\varnothing\text{ for some }1\le j\le J\right\}.
$$
Then $F_J$ is a finite set. Indeed, by Lemma \ref{lattice}, each $D_j^*(\mu)$ meets only finitely many of the balls $D_{\ell}^*$. Since $D_{\ell}\subset D_{\ell}^{*}$, the same holds for the balls $D_{\ell}$. For $\ell\notin F_m$, we have
\begin{center}
$D_\ell\bigcap\left(\bigcup_{j=1}^mD_j^*(\mu)\right)=\varnothing$ \quad and\quad
$D_\ell\bigcap\left(\bigcup_{j=1}^mD_j(\mu)\right)=\varnothing$.
\end{center}
This implies
$$
b_\ell(\mu_m)=b_\ell(\nu_m)=0
$$
for $\ell\notin F_m$. Since $F_m$ is a finite set, $\{b_\ell(\mu_m)\}_{\ell\geq1}$ and $\{b_\ell(\nu_m)\}_{\ell\geq1}$ tend to zero as $\ell\to\infty$. By Lemma~\ref{boundedness}, we know that $T_{\mu_m}$ and $T_{\nu_m}$ are compact. By the monotonicity of $\{a_j(\mu)\}$ and Lemma \ref{lattice}, we have
$$
0\le\frac{d(\nu-\nu_J)}{dv}=\sum_{j>J}a_j(\mu)\mathbf1_{D_j^*(\mu)}\le Na_{J+1}(\mu).
$$
By \eqref{ballmass}, we have
$$
M_r:=\sup_\ell\int_{D_\ell}K_\Omega(z,z)\,dv(z)<+\infty.
$$
It follows that
\begin{align*}
b_\ell(\nu)&=b_\ell(\nu_J)+\int_{D_\ell}K_\Omega(z,z)\,d(\nu-\nu_J)(z)\\
&\le b_\ell(\nu_J)+Na_{J+1}(\mu) \int_{D_\ell}K_\Omega(z,z)\,dv(z)\\
&\le b_\ell(\nu_J)+NM_ra_{J+1}(\mu).
\end{align*}
For fixed $J$, we have $b_\ell(\nu_J)=0$ for $\ell\notin F_J$. Letting $\ell\to+\infty$, we get
$$
0\le\limsup_{\ell\to\infty}b_\ell(\nu)\le NM_ra_{J+1}(\mu).
$$
Since $a_{J+1}(\mu)\to0$ as $J\to+\infty$, we conclude
that $b_\ell(\nu)\to0$. By Lemma~\ref{boundedness}, $T_\nu$ is compact. This proves
assertion~(1).\par
(2) For every $f\in A^2(\Omega)$, by Lemma \ref{local-domination}, we have
$$
\int_{D_j(\mu)}|f|^2\,d\mu\le C_ra_j(\mu)\int_{D_j^*(\mu)}|f|^2\,dv.
$$
It follows that
\begin{align*}
\langle T_{\mu_m}f,f\rangle&=\int_{\bigcup_{j=1}^mD_j(\mu)}|f|^2\,d\mu\le\sum_{j=1}^m\int_{D_j(\mu)}|f|^2\,d\mu\\
&\le C_r\sum_{j=1}^m a_j(\mu)\int_{D_j^*(\mu)}|f|^2\,dv=C_r\langle T_{\nu_m}f,f\rangle.
\end{align*}
Similarly, by Tonelli's theorem, Lemma \ref{lattice} and Lemma \ref{local-domination}, it yields
\begin{align*}
\langle T_\mu f,f\rangle&\le\sum_{j\ge1}\int_{D_j(\mu)}|f|^2\,d\mu\le C_r\sum_{j\ge1}a_j(\mu)\int_{D_j^*(\mu)}|f|^2\,dv=C_r\langle T_\nu f,f\rangle.
\end{align*}
Thus, we obtain
$$
0\le T_{\mu_m}\le C_rT_{\nu_m},\qquad 0\le T_\mu\le C_rT_\nu.
$$\par
(3)
Since $T_{\nu_m}$ and $T_\nu$ are compact operators, by (\ref{cw21}), we have
$$
0\le\langle T_{\nu_m}f,f\rangle\le\langle T_\nu f,f\rangle\le Na_1(\mu)\|f\|_{A^2(\Omega)}^2.
$$
Thus, we have $ 0\le T_{\nu_m}\le T_\nu\le Na_1(\mu)I.$ Together with $T_\mu\le C_rT_\nu$ , we obtain
$$
0\le T_\mu\le C_rNa_1(\mu)I.
$$
Hence, we get
$$
\|T_\mu\|=\sup_{\|f\|_{A^2(\Omega)}=1}\langle T_\mu f,f\rangle\le C_rNa_1(\mu),
$$
which proves assertion~(3). \par
(4) Note that $T_{\mu_m}$ and
$T_{\nu_m}$ are positive compact operators. By Lemma \ref{spectral-order} and $T_{\mu_m}\le C_rT_{\nu_m}$, we have
$$
\lambda_k(T_{\mu_m})\le C_r\lambda_k(T_{\nu_m}),\qquad k\ge1.
$$
This proves assertion~(4).\par
\textup{(5)}
Since $\mu_m\le\mu$, we have
$$
0\le T_{\mu_m}\le T_\mu.
$$
For every $f\in A^2(\Omega)$, Lemma~\ref{lattice}
and Lemma~\ref{local-domination} give
\begin{align*}
\langle (T_\mu-T_{\mu_m})f,f\rangle&=\int_{\Omega\setminus\bigcup_{j=1}^mD_j(\mu)}|f|^2\,d\mu\le\sum_{j>m}\int_{D_j(\mu)}|f|^2\,d\mu\\
&\le C_r\sum_{j>m}a_j(\mu)\int_{D_j^*(\mu)}|f|^2\,dv\le C_ra_{m+1}(\mu)\int_\Omega |f|^2\sum_{j>m}\mathbf1_{D_j^*(\mu)}\,dv\\
&\le C_rNa_{m+1}(\mu)\|f\|_{A^2(\Omega)}^2.
\end{align*}
Thus, we have
$$
0\le T_\mu-T_{\mu_m}\le C_rNa_{m+1}(\mu)I
$$
and
$$
\|T_\mu-T_{\mu_m}\|\le C_rNa_{m+1}(\mu).
$$
Since $T_{\mu_m}\le T_\mu$, by Lemma \ref{spectral-order}, it yields
\begin{equation}\label{eq1}
\lambda_k(T_{\mu_m})\le\lambda_k(T_\mu).
\end{equation}
For the upper bound, we obtain
\begin{equation}\label{eq2}\begin{split}
\lambda_k(T_\mu)
&=\inf_{\dim E=k-1}
  \sup_{\substack{f\perp E\\\|f\|_{A^2(\Omega)}=1}}
  \langle T_\mu f,f\rangle\\
&\le\inf_{\dim E=k-1}
  \sup_{\substack{f\perp E\\\|f\|_{A^2(\Omega)}=1}}
  \bigl(\langle T_{\mu_m}f,f\rangle
       +C_rNa_{m+1}(\mu)\bigr)\\
&=\lambda_k(T_{\mu_m})+C_rNa_{m+1}(\mu).
\end{split}\end{equation}
Therefore, combining (\ref{eq1}) with (\ref{eq2}), we get
$$
\lambda_k(T_{\mu_m})
\le\lambda_k(T_\mu)
\le\lambda_k(T_{\mu_m})+C_rNa_{m+1}(\mu),
\qquad k\ge1.
$$
This proves assertion~(5). The proof is complete.
\end{proof}

\begin{lemma}
Let $\mu$ be a positive Borel measure on $\Omega$ such that $T_\mu$ is compact on $A^2(\Omega)$. Then $A_j=T_{\mu|_{D_j}}$ and $L_j=T_{\mathbf1_{D_j^*}dv}$ are positive bounded operators and
\begin{equation}\label{domination}
0\le A_j\le C_rb_j(\mu)L_j,
\end{equation}
where $C_r$ is the constant in Lemma~\ref{near-diagonal}.
\end{lemma}
\begin{proof}
Since $\mu|_{D_j}\le\mu$ and $T_\mu$ is bounded, we have
$$
\int_{D_j}|f|^2\,d\mu\le \langle T_\mu f,f\rangle\le \|T_\mu\|\|f\|_{A^2(\Omega)}^2,\qquad f\in A^2(\Omega).
$$
Hence, by the Cauchy-Schwarz inequality, we obtain
$$
\left|\int_{D_j}f\overline g\,d\mu\right|\le \|T_\mu\|\|f\|_{A^2(\Omega)}\|g\|_{A^2(\Omega)},\qquad f,g\in A^2(\Omega).
$$
For each $f\in A^2(\Omega)$, by the Riesz representation
theorem, there exists a unique $u_f\in A^2(\Omega)$
such that
$$
\langle u_f,g\rangle=\int_{D_j}f\overline g\,d\mu,\qquad g\in A^2(\Omega)
$$
and
$$
\|u_f\|_2\le \|T_\mu\|\|f\|_{A^2(\Omega)}.
$$
Taking $g=K_\Omega(\,\cdot\,,z)$ and using the
reproducing property of $K_\Omega(z,w)$, we obtain
$$
u_f(z)=\int_{D_j}K_\Omega(z,w)f(w)\,d\mu(w)=A_jf(z).
$$
Hence, $A_j$ is bounded and
$$
\langle A_jf,g\rangle=\int_{D_j}f\overline g\,d\mu.
$$
Since
$$
\int_{D_j^*}|f|^2\,dv\le\|f\|_{A^2(\Omega)}^2,
$$
a similar argument shows that $L_j$ is bounded with $\|L_j\|\le1$ and
$$
\langle L_jf,g\rangle=\int_{D_j^*}f\overline g\,dv.
$$
In particular, $A_j$ and $L_j$ are positive. Finally, together with \eqref{localembedding}, it yields
$$
\langle A_jf,f\rangle=\int_{D_j}|f|^2\,d\mu\le C_rb_j(\mu)\int_{D_j^*}|f|^2\,dv=C_rb_j(\mu)\langle L_jf,f\rangle.
$$
Thus, it implies
$$
0\le A_j\le C_rb_j(\mu)L_j.
$$
This completes the proof.
\end{proof}

\begin{lemma}\label{localsum}
Let $\mu$ be a positive Borel measure on $\Omega$ such that $T_\mu$ is compact on $A^2(\Omega)$. Set
$$
\bar\mu=\sum_{j\ge1}\mu|_{D_j(\mu)},\qquad A^{\mu}_j=T_{\mu|_{D_j(\mu)}}.
$$
Then $T_{\bar\mu}$ is compact and
\begin{equation}\label{barsum}
T_\mu\le T_{\bar\mu}\le NT_\mu,\qquad T_{\bar\mu}=\sum_{j\ge1}A^{\mu}_j\quad\text{in operator norm}.
\end{equation}
\end{lemma}

\begin{proof}
By Lemma~\ref{lattice} and Tonelli's theorem, for every Borel set $E\subset\Omega$, we have
\begin{align*}
\bar\mu(E)=\sum_{j\ge1}\mu(E\cap D_j(\mu))=\sum_{j\ge1}\mu(E\cap D_j)=\int_E\sum_{j\ge1}\mathbf1_{D_j}(z)\,d\mu(z).
\end{align*}
Hence, we have $\mu\le\bar\mu\le N\mu.$ Since $T_\mu$ is compact, $\mu$ is finite and
$b_\ell(\mu)\to0$ as $\ell\to+\infty$. Then $\bar\mu$ is finite and
$$
0\le b_\ell(\bar\mu)\le Nb_\ell(\mu)\to0.
$$
By Lemma~\ref{boundedness},
$T_{\bar\mu}$ is compact. Moreover, for every
$f\in A^2(\Omega)$, it holds
$$
\langle T_\mu f,f\rangle\le\langle T_{\bar\mu}f,f\rangle\le N\langle T_\mu f,f\rangle.
$$
This implies $T_\mu\le T_{\bar\mu}\le NT_\mu$.\par
It remains to prove convergence of the operator series
in norm. For every $f\in A^2(\Omega)$, by Tonelli's theorem, we have
$$
\langle T_{\bar\mu}f,f\rangle=\int_\Omega|f|^2\,d\bar\mu=\sum_{j\ge1}\int_{D_j(\mu)}|f|^2\,d\mu\leq N\|T_\mu\|\|f\|_{A^2(\Omega)}^2<+\infty.
$$
Hence, for every $J\ge1$,
$$
\left\langle\left(T_{\bar\mu}-\sum_{j=1}^J A^{\mu}_j\right)f,f\right\rangle=\sum_{j>J}\int_{D_j(\mu)}|f|^2\,d\mu\ge0.
$$
In particular,
$T_{\bar\mu}-\sum_{j=1}^J A^{\mu}_j$ is a bounded positive
operator. Applying Lemma \ref{lattice}, Lemma \ref{local-domination}, Tonelli's theorem and using
$a_j(\mu)\le a_{J+1}(\mu)$ for $j>J$, we obtain
\begin{align*}
0\le
\left\langle
\left(T_{\bar\mu}-\sum_{j=1}^J A^{\mu}_j\right)f,f
\right\rangle
&\le C_r\sum_{j>J}a_j(\mu) \int_{D_j^*(\mu)}|f|^2\,dv\\
&\le C_ra_{J+1}(\mu) \sum_{j>J}\int_{D_j^*(\mu)}|f|^2\,dv\\
&=C_ra_{J+1}(\mu) \int_\Omega|f|^2 \sum_{j>J}\mathbf1_{D_j^*(\mu)}\,dv\\
&\le C_rNa_{J+1}(\mu)\|f\|_{A^2(\Omega)}^2.
\end{align*}
This implies
\begin{align*}
\left\|T_{\bar\mu}-\sum_{j=1}^J A^{\mu}_j\right\|
&=\sup_{\|f\|_{A^2(\Omega)}=1}\left\langle\left(T_{\bar\mu}-\sum_{j=1}^J A^{\mu}_j\right)f,f\right\rangle\\
&\le C_rNa_{J+1}(\mu).
\end{align*}
Since the compactness of $T_\mu$ implies
$a_{J+1}(\mu)\to0$ as $J\to+\infty$, we conclude that
$$
\lim_{J\to\infty}\left\|T_{\bar\mu}-\sum_{j=1}^J A^{\mu}_j\right\|=0.
$$
This proves \eqref{barsum}. The proof is complete.
\end{proof}
For a positive compact operator $T$ and $p>0$, we denote by $T^p$ the operator $h(T)$ corresponding to $h(t)=t^p$.
\begin{lemma}\label{localspectrum}
For each $j\ge1$, let $L_j=T_{\mathbf1_{D_j^*}dv}.$
Then $L_j$ is a positive compact operator on $A^2(\Omega)$. Moreover, there exist constants $c_{L,n},C_{L,n}>0$, depending only
on $L$ and $n$, such that
\begin{equation}\label{localexp}
\lambda_k(L_j)\le  e^{-c_{L,n} k^{1/n}},
\qquad j,k\ge1,
\end{equation}
and
\begin{equation}\label{localp}
\operatorname{Tr}(L_j^p)\le C_{L,n}p^{-n},
\quad j\ge1,\quad 0<p\le1.
\end{equation}
\end{lemma}
\begin{proof}
Set $q=(2L)^{-1}$, where $L>1$ is the constant in Lemma \ref{charts}. Since $2r<q/L$, Lemma \ref{charts} gives
$$D_j^*=B_\Omega(z_j,2r)\subset B_\Omega(z_j,q/L)\subset\Phi_{z_j}(q\mathbb{B}_n).$$
Define the operator
$$
U_j:A^2(\Omega)\longrightarrow A^2(\mathbb{B}_n),\qquad U_jf=(f\circ\Phi_{z_j})J_{z_j},
$$
where $J_{z_j}$ is the complex Jacobian determinant of $\Phi_{z_j}$. Since $\Phi_{z_j}$ and $J_{z_j}$ are holomorphic, $U_jf$ is holomorphic for any $f\in A^2(\Omega)$. By a change of variables, we have
\begin{align*}
\|U_jf\|_{A^2(\mathbb{B}_n)}^2
&=\int_{\mathbb{B}_n}
   |f(\Phi_{z_j}(\zeta))|^2|J_{z_j}(\zeta)|^2\,dv(\zeta)\\
&=\int_{\Phi_{z_j}(\mathbb{B}_n)}|f(w)|^2\,dv(w)\\
&\le\|f\|_{A^2(\Omega)}^2.
\end{align*}
Hence, $U_j:A^2(\Omega)\longrightarrow A^2(\mathbb{B}_n)$ is well defined. In particular, $U_j$ is bounded with $\|U_j\|\le1$, uniformly in $j$. Then consider the restriction operator
$$
R_q:A^2(\mathbb{B}_n)\longrightarrow A^2(q\mathbb{B}_n),\qquad R_qF=F|_{q\mathbb{B}_n}.
$$
Then we obtain $\|R_q\|\le1$ and
\begin{align*}
\langle L_jf,f\rangle&=\int_{D_j^*}|f|^2\,dv\le\int_{\Phi_{z_j}(q\mathbb{B}_n)}|f|^2\,dv\\
&=\int_{q\mathbb{B}_n}|f(\Phi_{z_j}(\zeta))|^2|J_{z_j}(\zeta)|^2\,dv(\zeta)=\|R_qU_jf\|_{A^2(q\mathbb{B}_n)}^2.
\end{align*}
Hence, we have
$$
0\le L_j\le (R_qU_j)^*(R_qU_j)=U_j^*R_q^*R_qU_j.
$$
We now compute the spectrum of $R_q^*R_q$.
Let
$$
e_\alpha(z)=c_\alpha z^\alpha,\qquad c_\alpha=\left(\frac{(n+|\alpha|)!}{\pi^n\alpha!}\right)^{1/2},\qquad \alpha=(\alpha_1,\cdots,\alpha_n)\in\mathbb{N}^n,
$$
be the orthonormal monomial basis of $A^2(\mathbb{B}_n)$, where
$$
|\alpha|=\alpha_1+\cdots+\alpha_n,\qquad\alpha!=\alpha_1!\cdots\alpha_n!.
$$
Making the change of variables $z=q\zeta$, we obtain
\begin{align*}
\langle R_qe_\alpha,R_qe_\beta\rangle_{A^2(q\mathbb{B}_n)}
&=\int_{q\mathbb{B}_n}e_\alpha(z)\overline{e_\beta(z)}\,dv(z)\\
&=q^{|\alpha|+|\beta|+2n}\int_{\mathbb{B}_n}e_\alpha(\zeta)\overline{e_\beta(\zeta)}\,dv(\zeta)\\
&=\delta_{\alpha\beta}q^{|\alpha|+|\beta|+2n}.
\end{align*}
Thus, we have
\begin{equation}\label{cw2027}
R_q^*R_qe_\alpha=q^{2(|\alpha|+n)}e_\alpha.
\end{equation}
 Let $P_\ell$ be the orthogonal projection onto the span of the monomials of total
 degree at most $\ell$. If $F=\sum_{\alpha\in\mathbb{N}^n}d_\alpha e_\alpha,$
then we obtain
$$
\|R_q(I-P_\ell)F\|_{A^2(q\mathbb{B}_n)}^2=\sum_{|\alpha|>\ell}  |d_\alpha|^2q^{2(|\alpha|+n)}\le q^{2(\ell+1+n)}\|F\|_{A^2(\mathbb{B}_n)}^2.
$$
Hence, as $\ell\to\infty$, we get
$$
\|R_q-R_qP_\ell\|\le q^{\ell+1+n}\to0.
$$
Since $R_qP_\ell$ has finite rank, $R_q$ is compact. By (\ref{cw2027}) and the completeness of the monomial basis, the eigenspace of $R_q^*R_q$ corresponding to $q^{2(\ell+n)}$ is spanned by the monomials of the total degree $\ell$. Thus this eigenvalue has multiplicity
$$
\#\left\{\alpha\in\mathbb N^n:|\alpha|=\ell\right\}=\binom{\ell+n-1}{n-1}.
$$
Set $N_{-1}=0$ and
$$
N_\ell=\sum_{u=0}^{\ell}\binom{u+n-1}{n-1}=\binom{\ell+n}{n}.
$$
Since $0<q<1$, the eigenvalues are ordered by increasing total degree. Thus, if $N_{\ell-1}<k\le N_\ell$,  we have
$$
\lambda_k(R_q^*R_q)=q^{2(\ell+n)}.
$$
Note that
$$
N_\ell=\frac{(\ell+1)(\ell+2)\cdots(\ell+n)}{n!}\le(\ell+n)^n.
$$
Since $k\le N_\ell$, we have $k^{1/n}\le\ell+n$.
It follows that
$$
\lambda_k(R_q^*R_q)=q^{2(\ell+n)}\le q^{2k^{1/n}}=e^{-2|\log q| k^{1/n}}.
$$
Since $R_q$ is compact and $U_j$ is bounded,
$R_qU_j$ is compact. Then $(R_qU_j)^*(R_qU_j)$
is a positive compact operator. It follows from the inequality
$$
0\le L_j\le(R_qU_j)^*(R_qU_j)
$$
and Lemma~\ref{spectral-order} that $L_j$ is compact and
$$
\lambda_k(L_j)\le\lambda_k\bigl((R_qU_j)^*(R_qU_j)\bigr)=s_k(R_qU_j)^2.
$$
By the ideal property of singular values and
$\|U_j\|\le1$, we have
$$
s_k(R_qU_j)\le\|U_j\|s_k(R_q)\le s_k(R_q).
$$
Hence, we have
$$
\lambda_k(L_j)\le s_k(R_q)^2=\lambda_k(R_q^*R_q)\le e^{-c_{L,n} k^{1/n}},\qquad c_{L,n}=2|\log q|>0.
$$
The constant $q$ depends only on $L$, so $c_{L,n}$  depends only on $L$. This proves \eqref{localexp}.\par
Finally, let $0<p\le1$. By the definition of the spectral power, $L_j^p$ is positive and compact with eigenvalues $\lambda_k(L_j)^p$.
By \eqref{localexp}, we have
$$
\sum_{k\ge1}\lambda_k(L_j)^p\le \sum_{k\ge1}e^{-c_{L,n}pk^{1/n}}.
$$
Since the function $x\mapsto e^{-c_{L,n}p x^{1/n}}$ is decreasing on $[0,\infty)$, we have
$$
e^{-c_{L,n}p k^{1/n}}\le\int_{k-1}^k e^{-c_{L,n}p x^{1/n}}\,dx.
$$
Hence, it yields
\begin{align*}
\sum_{k\ge1}\lambda_k(L_j)^p
&\le \int_0^\infty e^{-c_{L,n}px^{1/n}}\,dx\\
&=n\int_0^\infty e^{-c_{L,n}pt}t^{n-1}\,dt\\
&=\frac{n!}{(c_{L,n}p)^n}<+\infty.
\end{align*}
Thus, $L_j^p$ is trace class and
$$
\operatorname{Tr}(L_j^p)=\sum_{k\ge1}\lambda_k(L_j)^p\le C_{L,n}p^{-n},\qquad C_{L,n}=n!c_{L,n}^{-n}.
$$
This proves \eqref{localp}. The proof is complete.
\end{proof}

\section{Main results}
\subsection{Local masses and trace estimates}
Let $D_j(\mu)$ and $a_j(\mu)$ be as above. For every $h:[0,+\infty)\to[0,+\infty)$ with $h(0)=0$, rearrangement gives
$$
\sum_{j\ge1}h(a_j(\mu))=\sum_{j\ge1}h(b_j(\mu)).
$$
 Let $z_j(\mu)$ be the center of $D_j(\mu)$. We begin with the trace estimate for convex functions.
\begin{theorem}\label{convex}
Let $\mu$ be a positive Borel measure on $\Omega$ such that $T_\mu$ is compact on $A^2(\Omega)$. Suppose that $h$ is a convex increasing function on $[0,+\infty)$ with $h(0)=0$. There exists $B\ge1$, independent of $h$ and $\mu$, such that
\begin{equation}\label{convexestimate}
\sum_{j\ge1}h\!\left(\frac{a_j(\mu)}{B}\right)\le\Tr h(T_\mu)\le\sum_{j\ge1}h(Ba_j(\mu)).
\end{equation}
\end{theorem}
\begin{proof}
Let $\nu$  be as in Lemma~\ref{truncation}. Then $T_\nu$ is compact and $T_\mu\le C_rT_\nu,$ where $C_r$ is the constant in Lemma \ref{near-diagonal}. Let $\{f_k\}$ be an orthonormal basis of $A^2(\Omega)$ consisting of eigenfunctions of $T_\nu$ with $T_{\nu}f_k=\lambda_k(T_\nu)f_k$. Set
$$
q_{kj}=\int_{D_j^*(\mu)}|f_k(z)|^2{\,d} v(z).
$$
By Lemma \ref{lattice} and Tonelli's theorem, we obtain
\begin{equation}\label{weights}
\begin{split}
\sum_{j\geq1}q_{kj}&=\sum_{j\geq1}\int_{D_j^*(\mu)}|f_k(z)|^2{\,d} v(z)\\
&= \int_{\Omega}|f_k(z)|^2 \sum_{j\geq1}\mathbf1_{D_j^*(\mu)} {\,d}v(z)\\
& \le N\int_{\Omega}|f_k(z)|^2 {\,d}v(z)=N.
\end{split}\end{equation}
Notice that
\begin{equation}\begin{split}
\lambda_k(T_\nu)=\langle T_\nu f_k,f_k \rangle=\int_{\Omega}|f_k(z)|^2 d\nu(z)=\sum_{j\geq1}a_j(\mu)q_{kj}.
\end{split}
\end{equation}
 By Lemma \ref{spectral-order}, Jensen's inequality and Tonelli's theorem, it yields
\begin{align*}
\Tr h(T_\mu)
&\le\sum_{k\geq1} h\!\left(C_r\lambda_k(T_\nu)\right)\\
&=\sum_{k\geq1} h\!\left(\sum_{j\geq1}\frac{q_{kj}}N C_rNa_j(\mu)\right)\\
&\leq \sum_{k\geq1}\left((1-N^{-1}\sum_{j\geq1}q_{kj})h(0)+\frac1N\sum_{j\geq1}q_{kj}h(C_rNa_j(\mu))\right)\\
&=\frac1N\sum_{k\geq1,j\geq1}q_{kj}h(C_rNa_j(\mu))\\
&=\frac1N\sum_{j\geq1}h(C_rNa_j(\mu))\int_{D_j^*(\mu)}\sum_k|f_k(z)|^2{\,d} v(z)\\
&=\frac1N\sum_{j\geq1}h(C_rNa_j(\mu))\int_{D_j^*(\mu)}{K_\Omega}(z,z){\,d} v(z)\\
&\le\frac DN\sum_{j\geq1}h(C_rNa_j(\mu)),
\end{align*}
where $D=\sup_j\int_{D_j^*}{K_\Omega}(z,z){\,d} v(z)<+\infty$ by \eqref{ballmass}. Set $M=\max\{1,D/N\}$. Since  $h$ is convex and $h(0)=0$, we have $Mh(t)\le h(Mt)$ for every $t\ge0$. This implies
$$\Tr h(T_\mu)\le\sum_{j\geq1}h(MC_rNa_j(\mu)).$$

Conversely, let $A^{\mu}_j=T_{\mu|_{D_j(\mu)}}$ and $\bar\mu=\sum_{j\geq1}\mu|_{D_j(\mu)}$. Since $0\leq A^{\mu}_j\leq T_{\mu}$, each $A^{\mu}_j$ is compact by Lemma \ref{spectral-order}. By \eqref{barsum}, Lemma~\ref{trace-inequalities}, and \eqref{kernellower},
\begin{align*}
\Tr h(T_\mu)
&\ge\Tr h\!\left(\frac1NT_{\bar\mu}\right)\\
&\ge\sum_{j\geq1}\Tr h\!\left(\frac1NA^{\mu}_j\right)
\ge\sum_{j\geq1}h\!\left(\frac{\lambda_1(A^{\mu}_j)}N\right)\\
&=\sum_{j\geq1}h\!\left(\frac{\|A^{\mu}_j\|}N\right)
\ge\sum_{j\geq1}h\!\left(\frac{\langle A^{\mu}_jk_{z_j(\mu)},k_{z_j(\mu)}\rangle}N\right)\\
&=\sum_{j\geq1}h\!\left(\frac1N\int_{D_j(\mu)}
             \frac{|{K_\Omega}(z,z_j(\mu))|^2}{{K_\Omega}(z_j(\mu),z_j(\mu))}{\,d}\mu(z)\right)\\
&\ge\sum_{j\geq1}h\!\left(\frac{1}{C_KN}\int_{D_j(\mu)}{K_\Omega}(z,z){\,d}\mu(z)\right)
=\sum_{j\geq1}h\!\left(\frac{ a_j(\mu)}{C_KN}\right).
\end{align*}
Taking $B\ge\max\{1,MC_rN,C_KN\}$, we obtain \eqref{convexestimate}. The proof is complete.
\end{proof}

For concave functions, we have the following trace estimate.

\begin{theorem}\label{concave}
Let $\mu$ be a positive Borel measure on $\Omega$ such that $T_\mu$ is compact on $A^2(\Omega)$. Suppose that $h$ is a concave increasing function on $[0,+\infty)$ with $h(0)=0$. There exist $c_0,C_0>0$, independent of $h$ and $\mu$, such that
\begin{equation}\label{concaveestimate}
c_0\sum_{j\geq1}h(a_j(\mu))\le\Tr h(T_\mu)
\le C_0\sum_{\substack{j\ge1\\k\ge1}}h\!\left(a_j(\mu) e^{-c_{L,n}k^{1/n}}\right),
\end{equation}
where $c_{L,n}$ is defined in Lemma \ref{localspectrum}. If $h(t)/t^p$ is increasing for some $0<p\le1$, then
\begin{equation}\label{concavep}
\Tr h(T_\mu)\le \widetilde{C}p^{-n}\sum_{j\geq1}h(a_j(\mu)),
\end{equation}
where $\widetilde{C}$ is independent of $h$, $p$ and $\mu$.
\end{theorem}
\begin{proof}
Set $Q=\max\{1,C_r\}$, where $C_r$ is the constant in Lemma \ref{local-domination}. Define the measures $\sigma_j$ and $\sigma$ by
$$
d\sigma_j=\frac{\mathbf1_{D_j(\mu)}}{NQa_j(\mu)}{\,d}\mu,\qquad \sigma=\sum_{j\geq1}\sigma_j
$$
 with the convention $\sigma_j=0$ if $a_j(\mu)=0$. By \eqref{localembedding} and Lemma \ref{lattice}, for every $f\in A^2(\Omega)$, we have
\begin{equation}\label{sigmacontraction}
\int_\Omega|f|^2{\,d}\sigma
\le\frac{C_r}{NQ}\sum_{j\geq1}\int_{D_j^*(\mu)}|f|^2{\,d} v
\le\frac{C_r}{Q}\|f\|_{A^2(\Omega)}^2\le\|f\|_{A^2(\Omega)}^2.
\end{equation}
 Let $\{f_\ell\}$ be an orthonormal basis of $A^2(\Omega)$ consisting of eigenfunctions of $T_\mu$ with $T_{\mu}f_\ell=\lambda_\ell f_\ell$. Set
$$
p_{\ell j}=\int_\Omega|f_\ell|^2{\,d}\sigma_j.
$$
Then we have
$$
\sum_{j\geq1}p_{\ell j}=\sum_{j\geq1}\int_\Omega|f_\ell|^2{\,d}\sigma_j=\int_\Omega|f_\ell|^2{\,d}\sigma\le1
$$
and
\begin{equation}\label{ell}
\sum_{\ell\geq1} p_{\ell j}=\int_\Omega\sum_\ell|f_\ell(z)|^2{\,d}\sigma_j(z)=\frac1{NQa_j(\mu)}\int_{D_j(\mu)}{K_\Omega}(z,z){\,d}\mu(z)
=\frac1{NQ}\quad(a_j(\mu)>0).
\end{equation}
Note that
\begin{equation}\label{sigmadata}
\begin{gathered}
Q\sum_{j\geq1}a_j(\mu)p_{\ell j}
=\frac1N\sum_{j\geq1}\int_{D_j(\mu)}|f_\ell|^2{\,d}\mu \le\int_{\Omega}|f_{\ell}|^2d\mu=\langle T_{\mu}f_\ell,f_\ell\rangle=\lambda_{\ell}.
\end{gathered}
\end{equation}
Combining (\ref{sigmadata}) with Jensen's inequality, we obtain
$$
h(\lambda_\ell)\ge h\!\left(\sum_{j\geq1}p_{\ell j}Qa_j(\mu)\right)\ge\sum_{j\geq1}p_{\ell j}h(Qa_j(\mu)).
$$
Applying Tonelli's theorem and (\ref{ell}), we obtain
\begin{align*}
\Tr h(T_\mu)
&=\sum_{\ell\geq1} h(\lambda_\ell)
\ge\sum_{\ell\geq1,j\geq1}p_{\ell j}h(Qa_j(\mu))\\
&=\sum_{j\geq1}h(Qa_j(\mu))\sum_{\ell\geq1} p_{\ell j}
=\frac1{NQ}\sum_{j\geq1}h(Qa_j(\mu))
\ge c_0\sum_{j\geq1}h(a_j(\mu))
\end{align*}
with $c_0=\frac1{NQ}$. For the upper estimate, set $A^{\mu}_j=T_{\mu|_{D_j}(\mu)}$ and $L_{j}^{\mu}=T_{ \mathbf1_{D_j^{*}(\mu)dv}}$. By \eqref{barsum}, Lemma~\ref{trace-inequalities} and \eqref{domination}, it implies
\begin{align*}
\Tr h(T_\mu)
&\le\Tr h(T_{\bar{\mu}})
\le\sum_{j\geq1}\Tr h(A^{\mu}_j)\\
&=\sum_{j\geq1}\sum_{k\ge1}h(\lambda_k(A^{\mu}_j))
\le\sum_{j\geq1}\sum_{k\ge1}h\!\left(C_ra_j(\mu)\lambda_k(L_{j}^{\mu})\right).
\end{align*}
 By the concavity of $h$, we have $h(Mt)\le Mh(t)$ for $M\ge1$. It follows from  Lemma~\ref{localspectrum} that
\begin{align*}
\Tr h(T_\mu)
&\le\sum_{j\geq1}\sum_{k\ge1}h\!\left(C_ra_j(\mu) e^{-c_{L,n}k^{1/n}}\right)\\
&\le\max\{1,C_r\}\sum_{j\geq1}\sum_{k\ge1}h\!\left(a_j(\mu) e^{-c_{L,n}k^{1/n}}\right)\\
&=C_0\sum_{j\geq1}\sum_{k\ge1}h\!\left(a_j(\mu) e^{-c_{L,n}k^{1/n}}\right)
\end{align*}
with $C_0=\max\{1,C_r\}$. This proves \eqref{concaveestimate}.\par
If $h(t)/t^p$ is increasing, then we have $h(sb)\le s^ph(b)$ for $0<s\le1$ and $b\geq0$. In particular,
$$
h\!\left(a_j(\mu) e^{-c_{L,n}k^{1/n}}\right)
\le e^{-c_{L,n}p k^{1/n}}h(a_j(\mu)).
$$
Hence, we have
\begin{align*}
\Tr h(T_\mu)
&\le C_0\sum_{j\geq1}h(a_j(\mu))\sum_{k\ge1}e^{-c_{L,n}p k^{1/n}}\\
&\le C_0\frac{n!}{(c_{L,n}p)^n}\sum_{j\geq1}h(a_j(\mu))
= \widetilde{C}p^{-n}\sum_{j\geq1}h(a_j(\mu))
\end{align*}
with $\widetilde{C}= C_0\frac{n!}{c_{L,n}^n}$.
\end{proof}

Taking $h(t)=t^p$ gives the following Schatten class estimates.

\begin{corollary}\label{schatten}
Let $\mu$ be a positive Borel measure on $\Omega$ such that $T_{\mu}$ is compact on $A^2(\Omega)$. For $0<p<\infty$, $T_\mu\in S_p(A^2(\Omega))$ if and only if $\{\overline\mu_r(z_j)\}_{j\ge1}\in\ell^p.$ In particular, for $0<p\le1$, we have
\begin{equation}\label{schattenp}
c'\sum_{j\geq1}b_j(\mu)^p\le\Tr T_\mu^p\le C'p^{-n}\sum_{j\geq1}b_j(\mu)^p
\end{equation}
with $c',C'$ independent of $p$ and $\mu$. Also, for $p\ge1$, we obtain
\begin{equation}\label{schattenlarge}
B^{-p}\sum_{j\geq1}b_j(\mu)^p\le\Tr T_\mu^p\le B^p\sum_{j\geq1}b_j(\mu)^p,
\end{equation}
where $B$ is from Theorem~\ref{convex}.
\end{corollary}
\begin{proof}
 Using $\sum_{j\geq1} a_j(\mu)^p=\sum_{j\geq1} b_j(\mu)^p$, we apply Theorem~\ref{concave} to $h(t)=t^p$ when $0<p\le1$, and Theorem~\ref{convex} when $p\ge1$. This proves both estimates and both implications.
\end{proof}

We next compare finite sums of eigenvalues with finite sums of rearranged lattice densities.

\begin{corollary}\label{partialpowers}
Let $\mu$ be a positive Borel measure on $\Omega$ such that $T_{\mu}$ is compact on $A^2(\Omega)$. For every $\varepsilon>0$, there exist $c_\varepsilon,\widetilde{L}>0$ such that
\begin{equation}\label{partialestimate}
c_\varepsilon p^{n+\varepsilon}\sum_{j=1}^m a_j(\mu)^p
\le\sum_{j=1}^m\lambda_j(T_\mu)^p
\le \widetilde{L}p^{-n}\sum_{j=1}^m a_j(\mu)^p,
\qquad 0<p<1,\quad m\ge1.
\end{equation}
The constants are independent of $p$, $m$ and $\mu$. Also, only $c_\varepsilon$ depends on $\varepsilon$.
\end{corollary}
\begin{proof}
Let
$$\mu_m=\mu\bigg|_{\bigcup_{j=1}^m D_j(\mu)},$$
 as in Lemma~\ref{truncation} and write $L_{j}^{\mu}=T_{ \mathbf1_{D_j^{*}(\mu)dv}}$. For $0<p<1$, by Lemma~\ref{trace-inequalities}, \eqref{domination} and \eqref{localp}, we have
\begin{equation}\label{finitetrace}
\begin{aligned}
\Tr T_{\mu_m}^{\,p}
&\le\Tr\!\left(\sum_{j=1}^mT_{\mu|_{D_j(\mu)}}\right)^p\le\sum_{j=1}^m\Tr\!\left(T_{\mu|_{D_j(\mu)}}^{\,p}\right)\\
&\le\sum_{j=1}^m(C_ra_j(\mu))^p\Tr ((L^{\mu}_j)^p)\le C_{L,n,r}p^{-n}\sum_{j=1}^m a_j(\mu)^p,
\end{aligned}
\end{equation}
where $C_{L,n,r}=C_{L,n}\max\{1,C_r\}$ depends only on $L$, $n$ and $r$. Note that $(x+y)^p\le x^p+y^p$ for $x,y\geq0$ and $0<p<1$. Since
$$
\lambda_j(T_\mu)\leq\lambda_j(T_{\mu_m})+C_rNa_{m+1}(\mu),\qquad j\geq1,
$$
together with the monotonicity of $a_j(\mu)$, we obtain
\begin{align*}
\sum_{j=1}^m\lambda_j(T_\mu)^p
&\le\sum_{j=1}^m\big(\lambda_j(T_{\mu_m})+C_r Na_{m+1}(\mu)\big)^p\\
&\le\Tr T_{\mu_m}^p+\max\{1,NC_r\}\,ma_{m+1}(\mu)^p\\
&\le \widetilde{L}p^{-n}\sum_{j=1}^m a_j(\mu)^p,
\end{align*}
where $\widetilde{L}=C_{L,n,r}+\max\{1,NC_r\}$. This proves the upper estimate.\par
For the reverse estimate, set
$$
S=\sum_{j=1}^m a_j(\mu)^p,\qquad q=\frac{\varepsilon}{n+\varepsilon}\in(0,1),
$$
where $\varepsilon>0$. Note that
\begin{center}
$\sum_{j\geq1} a_j(\mu_m)^p=\sum_{j\geq1} b_j(\mu_m)^p$\quad and\quad $\mu_m|_{D_j(\mu)}=\mu|_{D_j(\mu)},\quad 1\leq j\leq m$.
 \end{center}
Applying Theorem~\ref{concave} to $T_{\mu_m}$, we have
\begin{equation}\label{partiallowertrace}
\Tr T_{\mu_m}^p\ge c_0\sum_{j\geq1} b_j(\mu_m)^p
\ge c_0\sum_{j=1}^m a_j(\mu)^p=c_0S.
\end{equation}
Applying \eqref{finitetrace} with exponent $pq$ and then Jensen's inequality for $t\rightarrow t^q$, we get
\begin{align*}
k\lambda_k(T_{\mu_m})^{pq}&\le\Tr T_{\mu_m}^{pq}\le C_{L,n,r}(pq)^{-n}\sum_{j=1}^m a_j(\mu)^{pq}\\
&\le C_{L,n,r}(pq)^{-n}m^{1-q}S^q.
\end{align*}
Hence, we obtain
\begin{equation}\label{tailpoint}
\lambda_k(T_{\mu_m})^p\le C_qp^{-n/q}m^{1/q-1}k^{-1/q}S
\end{equation}
with $C_q=C_{L,n,r}^{1/q}q^{-n/q}$. For any integer $A\ge1$, it yields
\begin{align*}
\sum_{k>Am}\lambda_k(T_{\mu_m})^p
&\le C_qp^{-n/q}m^{1/q-1}S\int_{Am}^\infty x^{-1/q}{\,d} x\\
&=C_q\frac q{1-q}p^{-n/q}A^{-(1-q)/q}S.
\end{align*}
Then we choose $D_q\ge1$ so that
$$
C_q\frac q{1-q}D_q^{-(1-q)/q}\le\frac{c_0}2.
$$
Set
$$
A=\left\lceil D_qp^{-n/(1-q)}\right\rceil,
$$
where $\lceil x\rceil$ denotes the smallest integer greater than or equal to $x$. Then we obtain
$$
\sum_{k>Am}\lambda_k(T_{\mu_m})^p \le\frac{c_0}{2}S.
$$
It follows from \eqref{partiallowertrace} that
$$
\sum_{k=1}^{Am}\lambda_k(T_{\mu_m})^p\ge\frac{c_0}2S.
$$
Then $T_{\mu_m}\le T_\mu$ gives
\begin{align*}
\frac{c_0}2S
\le\sum_{k=1}^{Am}\lambda_k(T_\mu)^p=\sum_{u=0}^{A-1}\sum_{j=1}^m\lambda_{um+j}(T_\mu)^p\le A\sum_{j=1}^m\lambda_j(T_\mu)^p.
\end{align*}
Since
$$
A\le(D_q+1)p^{-n/(1-q)},\qquad\frac n{1-q}=n+\varepsilon,
$$
we obtain
$$
\sum_{j=1}^m\lambda_j(T_\mu)^p\ge c_\varepsilon p^{n+\varepsilon}S
$$
with $c_\varepsilon=\frac{c_0}{2(D_q+1)}$. This proves \eqref{partialestimate}.
\end{proof}

\begin{theorem}\label{partialgeneral}
Let $\mu$ be a positive Borel measure on $\Omega$ such that $T_{\mu}$ is compact on $A^2(\Omega)$. Suppose that $h:[0,+\infty)\to[0,+\infty)$ is an increasing function with $h(0)=0$. Suppose that $h(t^s)$ is convex for some $s>0$. Then there exists $B_s\ge1$ such that
\begin{equation}\label{generalestimate}
\sum_{j=1}^m h\!\left(\frac{a_j(\mu)}{B_s}\right)
\le\sum_{j=1}^m h\!\left(\lambda_j(T_\mu)\right)
\le\sum_{j=1}^m h(B_sa_j(\mu)),\qquad m\ge1.
\end{equation}
The constant $B_s$ may depend on $s$ and is independent of $h$, $m$ and $\mu$.
\end{theorem}
\begin{proof}
Fix $\varepsilon=1$ and set $q=\frac12\min\{1,1/s\}$. By Corollary~\ref{partialpowers}, we obtain
$$
c_\varepsilon q^{n+\varepsilon}\sum_{j=1}^m a_j(\mu)^q\le\sum_{j=1}^m\lambda_j(T_\mu)^q\le\widetilde{L}q^{-n}\sum_{j=1}^m a_j(\mu)^q,\qquad m\ge1.
$$
Choosing $B_s\ge\max\{1,(c_\varepsilon q^{n+\varepsilon})^{-1/q},(\widetilde{L}q^{-n})^{1/q}\}$, we get
$$
\sum_{j=1}^m(a_j(\mu)/B_s)^q\le\sum_{j=1}^m\lambda_j(T_\mu)^q\le\sum_{j=1}^m(B_sa_j(\mu))^q,\qquad m\geq1.
$$
Set $F(t)=h(t^s)$ and $\Phi(t)=h(t^{1/q})=F(t^{1/(qs)})$. Since $qs<1$, $\Phi$ is a convex increasing function with $\Phi(0)=0$. Applying Lemma~\ref{weak-majorization} with $p=1$ to the preceding partial sums, we have
\begin{align*}
\sum_{j=1}^m h(a_j(\mu)/B_s)&=\sum_{j=1}^m\Phi((a_j(\mu)/B_s)^q)\\
&\le\sum_{j=1}^m\Phi(\lambda_j(T_\mu)^q)=\sum_{j=1}^m h(\lambda_j(T_\mu))\\
&\le\sum_{j=1}^m\Phi((B_sa_j(\mu))^q)=\sum_{j=1}^m h(B_sa_j(\mu)).
\end{align*}
\end{proof}
\begin{remark}
Taking $s=1$ in Theorem~3.5 and letting $m\to\infty$, we recover the convex trace estimates of Theorem~3.1, possibly with a different comparison constant.
\end{remark}

\noindent\textbf{Proof of Theorem~\ref{ou}.} Fix $0<p<\min\{1,1/a\}$. By Corollary~\ref{partialpowers}, there exist constants $\alpha_p,\beta_p>0$, independent of $m$, such that
\begin{equation}\label{eq:comparison}
\alpha_p\sum_{j=1}^{m}a_j(\mu)^p
\le\sum_{j=1}^{m}\lambda_j(T_\mu)^p
\le\beta_p\sum_{j=1}^{m}a_j(\mu)^p,
\qquad m\ge1.
\end{equation}
Since $\rho(t)/t^a$ is decreasing, for $1\le j\le m$, we have
$$
\frac{\rho(j)}{j^a}\ge\frac{\rho(m)}{m^a},\qquad\rho(j)^{-p}\le\frac{m^{ap}}{\rho(m)^p}j^{-ap}.
$$
As $ap<1$, we obtain
$$
\sum_{j=1}^{m}j^{-ap}\le1+\int_1^m t^{-ap}\,dt\le\frac{m^{1-ap}}{1-ap}.
$$
Together with the monotonicity of $\rho$, it yields
\begin{equation}\label{eq:rho-sum}
\frac{m}{\rho(m)^p}\le\sum_{j=1}^{m}\rho(j)^{-p}\le H_p\frac{m}{\rho(m)^p},\qquad H_p=\frac1{1-ap}.
\end{equation}
We shall also use
\begin{equation}\label{eq:growth}
\rho(m)\le\rho(1)m^a,
\qquad \rho(Lm)\le L^a\rho(m),
\qquad m,L\ge1.
\end{equation}\par
To treat both implications simultaneously, let
$$
(x_j,y_j)=\bigl(a_j(\mu),\lambda_j(T_\mu)\bigr)
\quad\text{or}\quad
(x_j,y_j)=\bigl(\lambda_j(T_\mu),a_j(\mu)\bigr).
$$
By \eqref{eq:comparison}, in either case, there exist $c_p,C_p>0$ such that
\begin{equation}\label{eq:xy}
c_p\sum_{j=1}^{m}x_j^p
\le\sum_{j=1}^{m}y_j^p
\le C_p\sum_{j=1}^{m}x_j^p,
\qquad m\ge1.
\end{equation}
For the first choice $(x_j,y_j)=\bigl(a_j(\mu),\lambda_j(T_\mu)\bigr)$, we may take $c_p=\alpha_p$ and $C_p=\beta_p$. For the second choice $(x_j,y_j)=\bigl(\lambda_j(T_\mu),a_j(\mu)\bigr)$, we may take $c_p=\beta_p^{-1}$ and $C_p=\alpha_p^{-1}$.\par
Suppose first that $x_j=O(\rho(j)^{-1})$. By enlarging the constant to include the finitely many initial terms, there exists $M>0$ such that
$$
x_j\le\frac{M}{\rho(j)},\qquad j\ge1.
$$
Note that $\{x_j\}_{j\geq1}$ and $\{y_j\}_{j\geq1}$ are non-negative and decreasing sequences. By the monotonicity of $y_j$, \eqref{eq:xy} and \eqref{eq:rho-sum}, we get
\begin{align*}
my_m^p\le\sum_{j=1}^{m}y_j^p\le C_p\sum_{j=1}^{m}x_j^p\le C_pM^p\sum_{j=1}^{m}\rho(j)^{-p}\le C_pM^pH_p\frac{m}{\rho(m)^p}.
\end{align*}
This implies
$$
y_m\le(C_pH_p)^{1/p}M\rho(m)^{-1}.
$$
Applying this argument to the two choices of $(x_j,y_j)$, it proves \textup{(1)}.\par
Next, suppose that $x_j=o(\rho(j)^{-1})$. For given $\delta>0$, there exists $J\ge1$ such that
$$
x_j\le\frac{\delta}{\rho(j)},\qquad j>J.
$$
For $m>J$, it follows from \eqref{eq:rho-sum}, \eqref{eq:growth} and \eqref{eq:xy} that
\begin{align*}
(\rho(m)y_m)^p
&\le C_p\frac{\rho(m)^p}{m}\sum_{j=1}^{m}x_j^p\\
&\le C_p\frac{\rho(m)^p}{m}\sum_{j=1}^{J}x_j^p
+C_p\delta^p\frac{\rho(m)^p}{m}\sum_{j=J+1}^{m}\rho(j)^{-p}\\
&\le C_p\rho(1)^p m^{ap-1}\sum_{j=1}^{J}x_j^p+C_pH_p\delta^p.
\end{align*}
Since $ap<1$, for each fixed $J$, the first term tends to zero as $m\to+\infty$. Thus
$$
\limsup_{m\to+\infty}(\rho(m)y_m)^p\le C_pH_p\delta^p.
$$
Letting $\delta\to0$, we obtain $\rho(m)y_m\to0$. Applying this argument to the two choices of $(x_j,y_j)$, it prove \textup{(2)}.

Finally, suppose that $x_j\asymp\rho(j)^{-1}$. Adjusting the constants to include the finitely many initial terms, there exist $\widetilde{c}_0,\widetilde{C}_0>0$ such that
$$
\frac{\widetilde{c}_0}{\rho(j)}\le x_j\le\frac{\widetilde{C}_0}{\rho(j)},\qquad j\ge1.
$$
By \eqref{eq:xy} and \eqref{eq:rho-sum}, we have
\begin{equation}\label{eq:y-sum}
d\frac{m}{\rho(m)^p}\le\sum_{j=1}^{m}y_j^p\le D\frac{m}{\rho(m)^p},\qquad m\ge1,
\end{equation}
where $d=c_p\widetilde{c}_0^p$ and $D=C_p\widetilde{C}_0^pH_p$. The upper estimate in \eqref{eq:y-sum} and the monotonicity of $(y_j)$ give
\begin{equation}\label{eq:y-upper}
y_m\le D^{1/p}\rho(m)^{-1}.
\end{equation}
Since $1-ap>0$, there exists an integer $L_0\ge2$ such that $dL_0^{1-ap}\ge2D$. Applying the lower estimate in \eqref{eq:y-sum} at $L_0m$ and the upper estimate in \eqref{eq:y-sum} at $m$, and then using \eqref{eq:growth}, we obtain
\begin{align*}
\sum_{j=m+1}^{L_0m}y_j^p
&=\sum_{j=1}^{L_0m}y_j^p-\sum_{j=1}^{m}y_j^p\\
&\ge d\frac{L_0m}{\rho(L_0m)^p}-D\frac{m}{\rho(m)^p}\\
&\ge\bigl(dL_0^{1-ap}-D\bigr)\frac{m}{\rho(m)^p}\\
&\ge\frac d2L_0^{1-ap}\frac{m}{\rho(m)^p}.
\end{align*}
Since $y_j\le y_m$ for $j>m$, we obtain
$$
\sum_{j=m+1}^{L_0m}y_j^p\le(L_0-1)my_m^p\le L_0my_m^p.
$$
This means $y_m^p\ge(d/2)L_0^{-ap}\rho(m)^{-p}$. Hence, it gives
\begin{equation}\label{eq:y-lower}
y_m\ge\left(\frac d2\right)^{1/p}L_0^{-a}\rho(m)^{-1}.
\end{equation}
Combining \eqref{eq:y-upper} and \eqref{eq:y-lower}, we have $y_m\asymp\rho(m)^{-1}$. Applying the argument in both orders, we prove \textup{(3)}.

\subsection{Berezin transforms and trace estimates}
For a bounded operator $T$ on $A^2(\Omega)$, the Berezin transform of $T$ is defined by
$$
\widetilde T(z)=\langle Tk_z,k_z\rangle,\qquad z\in\Omega.
$$
Let $d\lambda(z)=K_\Omega(z,z)\,dv(z)$. If $T$ is positive and compact, then
$$
\Tr(T)=\int_\Omega\widetilde T(z)\,d\lambda(z).
$$
In particular, for a positive Borel measure $\mu$ on $\Omega$ such that $T_\mu$ is bounded on $A^2(\Omega)$, we write $\widetilde\mu=\widetilde{T_\mu}$. By the quadratic-form representation of $T_\mu$, we have
\begin{equation}\label{berezin-definition}
\widetilde\mu(z)=\int_\Omega |k_z(w)|^2\,d\mu(w)=\frac{1}{K_\Omega(z,z)}\int_\Omega |K_\Omega(w,z)|^2\,d\mu(w).
\end{equation}
The following result is standard and well known.
\begin{lemma}\label{berezin-jensen}
Let $T$ be a positive compact operator on $A^2(\Omega)$. Suppose that $h:[0,+\infty)\to[0,+\infty)$ is an increasing function with $h(0)=0$. Then the following inequalities hold.
\begin{enumerate}
\item[\textup{(1)}] If h is convex, then
$$
\int_\Omega h(\widetilde T(z))\,d\lambda(z)\le\Tr h(T);
$$
\item[\textup{(2)}] If h is concave, then
$$\Tr h(T)\le\int_\Omega h(\widetilde T(z))\,d\lambda(z).$$
\end{enumerate}
\end{lemma}
\begin{lemma}\label{berezin-sampling}
There exists a constant $S\ge1$ such that for any $f\in A^2(\Omega)$, we have
\begin{equation}\label{kernel-bessel}
\sum_{j\ge1}|\langle f,k_{z_j}\rangle|^2\le S\|f\|_{A^2(\Omega)}^2.
\end{equation}
Moreover, for every positive Toeplitz operator $T_\mu$, there are  $C_K>0$ and $C_r>0$, which are defined in Lemma~\ref{near-diagonal},  such that
\begin{equation}\label{berezin-local-comparison}
\frac{1}{C_K}b_j(\mu)\le\widetilde\mu(z_j)
\le C_r\int_{D_j}\widetilde\mu(z)\,d\lambda(z).
\end{equation}
\end{lemma}
\begin{proof}
By \eqref{mean} and Lemma \ref{lattice}, we have
$$
\sum_{j\geq1}|\langle f,k_{z_j}\rangle_{A^2(\Omega)}|^2
=\sum_{j\geq1}\frac{|f(z_j)|^2}{K_\Omega(z_j,z_j)}
\le C_r\sum_{j\geq1}\int_{D_j}|f|^2\,dv
\le C_rN\|f\|_{A^2(\Omega)}^2.
$$
This proves \eqref{kernel-bessel} with $S=\max\{1,C_rN\}$. Since $r<r_0$, it follows from \eqref{kernellower} that
$$
\widetilde\mu(z_j)
\ge\int_{D_j}\frac{|K_\Omega(w,z_j)|^2}{K_\Omega(z_j,z_j)}\,d\mu(w)
\ge \frac{1}{C_K}\int_{D_j}K_\Omega(w,w)\,d\mu(w)=\frac{1}{C_K}b_j(\mu).
$$
For fixed $w\in\Omega$, applying \eqref{mean}, it yields
$$
\frac{|K_\Omega(z_j,w)|^2}{K_\Omega(z_j,z_j)}
\le C_r\int_{D_j}|K_\Omega(z,w)|^2\,dv(z).
$$
Integrating with respect to $\mu$ and using Tonelli's theorem, we obtain
\begin{align*}
\widetilde\mu(z_j)
&\le C_r\int_{D_j}\int_\Omega|K_\Omega(z,w)|^2\,d\mu(w)\,dv(z)\\
&=C_r\int_{D_j}\widetilde\mu(z)K_\Omega(z,z)\,dv(z)\\
&=C_r\int_{D_j}\widetilde\mu(z)\,d\lambda(z),
\end{align*}
which proves the second inequality in \eqref{berezin-local-comparison}.
\end{proof}
\begin{remark}\label{11.23}
Let $\mu$ be a positive Borel measure such that $T_{\mu}$ is bounded. For each $f\in A^2(\Omega)$, \eqref{kernel-bessel} implies $\langle f,k_{z_j}\rangle\to0$. Thus, $k_{z_j}\rightharpoonup0$. If $T_\mu$ is compact, then $\|T_\mu k_{z_j}\|_{A^2(\Omega)}\to0$. This means $\widetilde\mu(z_j)\to0$. Conversely, $\widetilde\mu(z_j)\to0$ and \eqref{berezin-local-comparison} imply $b_j(\mu)\to0$. Thus, Lemma~\ref{boundedness} implies $T_\mu$ is compact. Hence, $T_\mu$ is compact if and only if $\widetilde\mu(z_j)\to0.$
\end{remark}

Let $\{\beta_j(\mu)\}$ be the decreasing rearrangement of $\{\widetilde\mu(z_j)\}_{j\ge1}$. By \eqref{berezin-local-comparison} and rearrangement, we have
\begin{equation}\label{rearranged-berezin-lower}
a_j(\mu)\le C_K\beta_j(\mu),\qquad j\ge1.
\end{equation}
For the original $r$-lattice $\{z_j\}_{j\geq1}$, define
\begin{equation}\label{kernel-columns}
Q_i(z)=\int_{D_i^*}|k_z(w)|^2\,dv(w),\qquad\mathcal C_p=\sup_{i\ge1}\sum_{j\ge1}Q_i(z_j)^p,
\qquad p>0.
\end{equation}
Thus, $Q_i$ is the Berezin transform of the positive compact operator $T_{\mathbf1_{D_i^*}dv}$.

\begin{lemma}\label{column-properties}
For every $z\in\Omega$ and $i\ge1$, we have
\begin{equation}\label{column-row-bounds}
0\le Q_i(z)\le1,\qquad \sum_{i\geq1}Q_i(z)\le N,
\end{equation}
where $N$ is the constant in Lemma~\ref{lattice}. Moreover, $\mathcal C_q<+\infty$ for every $q\ge1$. For $0<p<1$, finiteness of $\mathcal C_p$ is equivalent to finiteness of the same expression with $D_i^*$ replaced by $D_i$.
\end{lemma}
\begin{proof}
The first two assertions follow from $\|k_z\|_{A^2(\Omega)}=1$ and Lemma~\ref{lattice}. Applying \eqref{kernel-bessel} to $K_\Omega(\cdot,w)$, we have
$$
\sum_{j\geq1}|k_{z_j}(w)|^2=\sum_{j\geq1}\frac{|K_\Omega(z_j,w)|^2}{K_\Omega(z_j,z_j)}\le SK_\Omega(w,w).
$$
By Tonelli's theorem and \eqref{ballmass}, we obtain
$$
\sum_{j\geq1}Q_i(z_j)\le S\int_{D_i^*}K_\Omega(w,w)\,dv(w)\le M^*_r,
$$
uniformly in $i$, where $M^*_r=S\sup_{i}\lambda(D_i^*)<+\infty$. Since $0\le Q_i\le1$, we have $Q_i^q\le Q_i$ for $q\ge1$. This implies $\mathcal C_q<+\infty$ for $q\ge1$.

Write $Q_i^0(z)=\int_{D_i}|k_z(w)|^2\,dv(w)$. Clearly, $Q_i^0\le Q_i$.  Thus, we have
$$
\sup_{i\ge1}\sum_{j\ge1}Q_i^0(z_j)^p\leq\sup_{i\ge1}\sum_{j\ge1}Q_i(z_j)^p.
$$
Conversely, let $I_i=\{\ell:D_\ell\cap D_i^*\ne\varnothing\}$. By Lemma~\ref{lattice}, $\#I_i\le N$ uniformly in $i$, and $\mathbf1_{D_i^*}\le\sum_{\ell\in I_i}\mathbf1_{D_\ell}$. Hence, we get
$$
\sum_{j\geq1}Q_i(z_j)^p\le\sum_{\ell\in I_i}\sum_{j\geq1}Q_\ell^0(z_j)^p\le N\sup_\ell\sum_{j\geq1}Q_\ell^0(z_j)^p.
$$
This proves the equivalence.
\end{proof}

\begin{theorem}\label{berezin-convex}
Let $h:[0,+\infty)\to [0,+\infty)$ be an increasing convex function with $h(0)=0$. Suppose that $\mu$ is a positive Borel measure on $\Omega$ such that $T_\mu$ is compact on $A^2(\Omega)$. Then there is $\widetilde B\ge1$, independent of $h$, $m$ and $\mu$, such that
\begin{equation}\label{berezin-convex-partial}
\sum_{j=1}^m h\!\left(\frac{\beta_j(\mu)}{\widetilde{B}}\right)
\le\sum_{j=1}^m h(\lambda_j(T_\mu))
\le\sum_{j=1}^m h(\widetilde{B}\beta_j(\mu)),
\qquad m\ge1.
\end{equation}
In particular, we have
\begin{equation}\label{berezin-convex-trace}
\sum_{j\ge1}h\!\left(\frac{\widetilde\mu(z_j)}{\widetilde{B}}\right)
\le\Tr h(T_\mu)
\le\sum_{j\ge1}h(\widetilde{B}\widetilde\mu(z_j)).
\end{equation}
Moreover, there is also a constant $B_0\ge1$, independent of $h$ and $\mu$, such that
\begin{equation}\label{berezin-convex-integral}
\int_\Omega h(\widetilde\mu(z))\,d\lambda(z)
\le\Tr h(T_\mu)
\le\int_\Omega h(B_0\widetilde\mu(z))\,d\lambda(z).
\end{equation}
\end{theorem}
\begin{proof}
Choose an orthonormal system $\{e_k\}$ in $A^2(\Omega)$ such that $T_{\mu}e_k=\lambda_k(T_\mu)e_k$ for all $k\geq1$. Fix $m\geq1$ and a finite set $F\subset\mathbb{N}$ with $\#F=m$. Set
$$
t_k=\sum_{j\in F}|\langle e_k,k_{z_j}\rangle|^2.
$$
By \eqref{kernel-bessel}, we have $0\le t_k\le S$, where $S\geq1$ is independent of $F$. By Bessel's inequality and $\|k_{z_j}\|_{A^2(\Omega)}=1$, we have
$$
\sum_{k\geq1}t_k=\sum\limits_{j\in F}\sum\limits_{k\geq1}|\langle e_k,k_{z_j}\rangle|^2\le m.
$$
It follows from the spectral expansion of $T_{\mu}$ that
\begin{equation}\label{oy1}
\sum_{j\in F}\widetilde\mu(z_j)=\sum_{j\in F}\langle T_{\mu}k_{z_j},k_{z_j}\rangle=\sum_{j\in F}\sum_{k\geq1}\lambda_{k}(T_{\mu})\left|\langle e_k, k_{z_j}\rangle\right|^2=\sum_{k\geq1}\lambda_k(T_{\mu})t_k.
\end{equation}
 Take $u_k=t_k/S$. Then  we have $0\le u_k\le1$ and
 $$\sum_{k\geq1}u_k= \sum_{k\geq1}\frac{t_k}{S}\leq m/S\leq m.$$
 Since $\{\lambda_k(T_{\mu})\}_{k\geq1}$ is decreasing, we obtain
\begin{equation}\begin{split}\label{oy2}
\sum_{k\geq1}\lambda_k(T_{\mu})u_k
&\le\sum_{k=1}^m\lambda_k(T_{\mu})u_k
       +\lambda_m(T_{\mu})\left(m-\sum_{k=1}^mu_k\right)\\
&\leq\sum_{k=1}^m\lambda_k(T_{\mu})u_k
       +\sum_{k=1}^m\lambda_k(T_{\mu})\left(1-u_k\right)
=\sum_{k=1}^m\lambda_k(T_{\mu}).
\end{split}\end{equation}
Combining (\ref{oy1}) with (\ref{oy2}) and taking the supremum over all such sets $F$, it yields
\begin{equation}\label{berezin-kyfan}
\sum_{j=1}^m\beta_j(\mu)=\sup_{\#F=m}\sum\limits_{j\in F}\widetilde\mu(z_j)\le S\sum_{j=1}^m\lambda_j(T_{\mu}),
\qquad m\ge1.
\end{equation}
Applying Lemma~\ref{weak-majorization} with $p=1$, $x_j=\beta_{j}(\mu)/S$, $y_j=\lambda_{j}(T_{\mu})$ and $\Phi=h$, we get
$$
\sum_{j=1}^m h\!\left(\frac{\beta_j(\mu)}{S}\right)\le\sum_{j=1}^m h(\lambda_j(T_\mu)).
$$
For the right-hand inequality, by Theorem~\ref{partialgeneral} with $s=1$ and \eqref{rearranged-berezin-lower}, we have
$$
\sum_{j=1}^mh(\lambda_j(T_{\mu}))\le\sum_{j=1}^mh(B_1a_j(\mu))\le\sum_{j=1}^mh(B_1C_K\beta_j(\mu)).
$$
Hence, (\ref{berezin-convex-partial}) holds with $\widetilde{B}=\max\{1,S,B_1C_K\}$. Letting $m\to\infty$ and using monotone convergence, we obtain \eqref{berezin-convex-trace}.
 We next prove the integral estimate.  By Lemma~\ref{berezin-jensen}, we have
 $$
 \int_{\Omega}h(\widetilde{\mu}(z))d\lambda(z)\leq\Tr h(T_{\mu}).
 $$
For the second inequality in \eqref{berezin-convex-integral}, choose a fixed constant $\widehat{M}$ such that
$$
\widehat{M}\geq\max\left\{1,N,\sup_{j \geq1}\lambda(D_j)\right\},\qquad \lambda(D_j)=\int_{D_j}K_{\Omega}(z,z)dv(z).
$$
By (\ref{berezin-local-comparison}), we obtain
$$
\widetilde{B}\widetilde{\mu}(z_j)\leq \widetilde{B} C_r \int_{D_j}\widetilde{\mu}(z)d\lambda(z)=\frac{1}{\widehat{M}}\int_{D_j}\widetilde{B} C_r \widehat{M} \widetilde{\mu}(z)d\lambda(z).$$
 The measure $\widehat{M}^{-1}\lambda|_{D_j}$ has mass at most one. Applying Jensen's inequality and $h(0)=0$, it yields
$$
h(\widetilde{B}\widetilde\mu(z_j))
\le\frac{1}{\widehat{M}}\int_{D_j}h(\widetilde{B}C_r\widehat{M}\widetilde\mu(z))\,d\lambda(z).
$$
Combining this estimate with (\ref{berezin-convex-trace}), Tonelli's theorem, and $\sum\limits_{j\geq1}\mathbf{1}_{D_j}\leq N$, we obtain
\begin{align*}
\Tr h(T_\mu)&\leq \sum\limits_{j\geq1}h(\widetilde{B}\widetilde{\mu}(z_j))
\leq\frac{1}{\widehat{M}}\int_{\Omega}h(\widetilde{B}C_r\widehat{M}\widetilde\mu(z))\sum\limits_{j\geq1}1_{D_j}\,d\lambda(z)\\
&\le\frac {N}{\widehat{M}}\int_\Omega h(\widetilde{B}C_r\widehat{M}\widetilde\mu(z))\,d\lambda(z)
\le\int_\Omega h(B_{0}\widetilde\mu(z))\,d\lambda(z),
\end{align*}
where $B_{0}=\max\{1,\widetilde{B} C_{r}\widehat{M}\}$ and $N/\widehat{M}\leq1$. This proves (\ref{berezin-convex-integral}) and completes the proof.
\end{proof}

The next theorem characterizes the condition $\mathcal C_p<+\infty$ in terms of two-sided trace estimates for the sampled Berezin transform.

\begin{theorem}\label{berezin-concave}
For $0<p<1$, the following assertions are equivalent:
\begin{enumerate}
\item[\textup{(i)}] $\mathcal C_p<\infty$;
\item[\textup{(ii)}] there is $B_p\ge1$ such that, for every positive Borel measure $\mu$ for which $T_{\mu}$ is compact on $A^2(\Omega)$ and every increasing concave function $h:[0,+\infty)\to[0,+\infty)$ with $h(0)=0$ and $h(t)/t^p$ increasing on $(0,+\infty)$,
\begin{equation}\label{berezin-concave-trace}
B_p^{-1}\sum_{j\ge1}h(\widetilde\mu(z_j))
\le\Tr h(T_\mu)
\le B_p\sum_{j\ge1}h(\widetilde\mu(z_j)).
\end{equation}
\end{enumerate}
The constant may depend on $p$ and $\mathcal C_p$, but not on $h$ or $\mu$.
\end{theorem}
\begin{proof}
Suppose that (ii) holds. Set
$$
d\nu_{i}=\mathbf{1}_{D_i^{*}}dv,\qquad L_{i}=T_{\nu_i}.
$$
By Lemma \ref{localspectrum}, $L_i$ is positive and compact. The Berezin transform of $L_i$ is
$$
\widetilde{\nu}_i(z)=\langle L_i k_z,k_z\rangle=\int_{D_i^*}|k_z(w)|^2dv(w)=Q_{i}(z).
$$
Take $h(t)=t^p$. Since $0<p<1$ and $h(t)/t^p=1$ for $t>0$, $h(t)=t^p$ satisfies the hypotheses in (ii). Applying the left-hand
inequality in \eqref{berezin-concave-trace} to $L_i$ and
using \eqref{localp}, we obtain
$$
\sum_{j\ge1}Q_i(z_j)^p\le B_p\Tr(L_i^p)\le C_{L,n} B_p p^{-n},
$$
where $B_p$ and $C_{L,n}$ are independent of $i$. Taking the supremum
over $i$, we have
$$\mathcal C_p\le C_{L,n} B_p p^{-n}<+\infty.$$
Thus, (ii) implies (i).\par
Conversely, suppose that $\mathcal C_p<+\infty$. Let $\mu$ be a positive Borel measure such that $T_\mu$ is compact on $A^2(\Omega)$, and let $h$ satisfy the hypotheses in (ii). Since $\Omega$ is bounded, $1\in A^2(\Omega)$ and
$$
\mu(\Omega)=\langle T_\mu 1,1\rangle
\le \|T_\mu\|v(\Omega)<+\infty.
$$
Hence, it follows from \eqref{localembedding} that
\begin{equation}\label{oy5}
\int_{D_i}|f(z)|^2d\mu(z)\leq C_rb_i(\mu)\int_{D_i^*}|f(w)|^2dv(w)
\end{equation}
for any $f\in A^2(\Omega)$. Set
$$
Q_i^\mu(z)=\int_{D_i^*(\mu)}|k_z(w)|^2\,dv(w).
$$
Since the $D_{i}^{*}(\mu)$ are the enlarged lattice balls corresponding to the rearranged masses, (\ref{column-row-bounds}) and the definition of $\mathcal C_p$ give
\begin{equation}\label{reordered-column-bounds}
0\le Q_i^\mu(z)\le1,\qquad
\sum_{i\ge1}Q_i^\mu(z)\le N,\qquad
\sup_{i\ge1}\sum_{j\ge1}Q_i^\mu(z_j)^p\leq\mathcal C_p.
\end{equation}
Fix $z\in\Omega$.  Note that
$$
\sum_{i\ge1}a_i(\mu)Q_i^\mu(z)
\le a_1(\mu)\sum_{i\ge1}Q_i^\mu(z)\le Na_1(\mu).
$$
Applying \eqref{oy5} to $f=k_z$, we obtain
\begin{equation}\label{berezin-column-domination}
\begin{aligned}
\widetilde\mu(z)
&=\int_\Omega |k_z(w)|^2\,d\mu(w)\\
&\le\sum_{i\ge1}\int_{D_i(\mu)}|k_z(w)|^2\,d\mu(w)\\
&\le C_r\sum_{i\ge1}a_i(\mu)
          \int_{D_i^*(\mu)}|k_z(w)|^2\,dv(w)
 =C_r\sum_{i\ge1}a_i(\mu)Q_i^\mu(z)<+\infty.
\end{aligned}
\end{equation}
Since $h$ is concave and $h(0)=0$, we have $h(At)\le A h(t)$ for $ A\ge1$ and $t\ge0.$ By concavity, for $s,t\geq0$ with $s+t>0$,
$$
h(s)\ge\frac{s}{s+t}h(s+t),
\qquad
h(t)\ge\frac{t}{s+t}h(s+t).
$$
Hence, $h(s+t)\le h(s)+h(t)$. Furthermore, by the monotonicity of $h(t)/t^p$, we get  $h(ut)\le u^p h(t)$ for $t\geq0$ and $0\leq u\le1$. In particular, since $h(u)\le u^p h(1)$ for $0\le u\le1$, $h$ is continuous at zero. Since $h$ is concave,
it is also continuous on $(0,+\infty)$.

Set $C_*=\max\{1,C_r\}$. Applying subadditivity to finite sums and using the continuity of $h$, we obtain, for every $z\in\Omega$,
$$
\begin{aligned}
h(\widetilde\mu(z))\le C_* h\!\left(\sum_{i\ge1}a_i(\mu)Q_i^\mu(z)\right)\le C_*\sum_{i\ge1}h(a_i(\mu)Q_i^\mu(z))\le C_*\sum_{i\ge1}Q_i^\mu(z)^p h(a_i(\mu)).
\end{aligned}
$$
 Evaluating at
$z=z_j$, summing over $j$, and interchanging the nonnegative
sums, we deduce from \eqref{reordered-column-bounds} that
\begin{align*}
\sum_{j\ge1}h(\widetilde\mu(z_j))\le C_*\sum_{i\ge1}h(a_i(\mu))\sum_{j\ge1}Q_i^\mu(z_j)^p\le C_*\mathcal C_p\sum_{i\ge1}h(a_i(\mu))\le \frac{C_*\mathcal C_p}{c_0}\Tr h(T_\mu),
\end{align*}
where the last inequality is the lower bound in \eqref{concaveestimate}. For the other direction, by \eqref{concavep}, we get
$$
\Tr h(T_\mu)\le \widetilde{C}p^{-n}\sum_{i\ge1}h(a_i(\mu)).
$$
Since $\{a_i(\mu)\}_{i\geq1}$ is the decreasing rearrangement of $\{b_j(\mu)\}_{j\geq1}$, we have
$$
\sum_{i\ge1}h(a_i(\mu))=\sum_{j\ge1}h(b_j(\mu)).
$$
By \eqref{berezin-local-comparison}, $b_j(\mu)\le C_K\widetilde\mu(z_j)$. Taking $A_r=\max\{1,C_K\}$ and using the monotonicity and concavity of $h$, we obtain
$$
\Tr h(T_\mu)
\le \widetilde{C}p^{-n}\sum_{j\ge1}h(b_j(\mu))
\le\widetilde{ C}p^{-n}A_r\sum_{j\ge1}h(\widetilde\mu(z_j)).
$$
Hence, both inequalities in
\eqref{berezin-concave-trace} hold with
$$
B_p=\max\left\{1,\frac{C_*\mathcal C_p}{c_0},  \widetilde{C}p^{-n}A_r\right\}.
$$
This constant depends only on $p$ and $\mathcal C_p$, and is independent of $h$ and $\mu$.
\end{proof}

Under the condition $\mathcal C_p<+\infty$, we next compare finite partial sums of powers of the eigenvalues
with those of the rearranged Berezin transform values.

\begin{theorem}\label{berezin-partial-powers}
 Let $0<p<1$ satisfy $\mathcal C_p<+\infty$. Suppose that $\mu$ is a positive Borel measure on $\Omega$ such that $T_{\mu}$ is compact on $A^2(\Omega)$. For every $p\le q<1$, there exist constants $c_{p,q},C_{p,q}>0$ such that
\begin{equation}\label{berezin-partial-q}
c_{p,q}\sum_{j=1}^m\beta_j(\mu)^q
\le\sum_{j=1}^m\lambda_j(T_\mu)^q
\le C_{p,q}\sum_{j=1}^m\beta_j(\mu)^q,
\qquad m\ge1.
\end{equation}
The constants  are independent of $m$ and $\mu$.
\end{theorem}

\begin{proof}
Fix $q\in[p,1)$ and an integer $m\ge1$. Let $F\subset\mathbb N$ satisfy $\#F=m$. By the definition of the
decreasing rearrangement, we have
$$
\sum_{j=1}^m\beta_j(\mu)^q=\sup_{\substack{F\subset\mathbb N\\ \#F=m}}\sum_{j\in F}\widetilde\mu(z_j)^q.
$$
Let
$$
Q_i^\mu(z)=\int_{D_i^*(\mu)}|k_z(w)|^2\,dv(w),
$$
where $D_i^*(\mu)$ is the enlarged ball corresponding
to $a_i(\mu)$. By \eqref{reordered-column-bounds}, we obtain
$$
0\le Q_i^\mu(z)\le1,\qquad \sum_{i\geq1}Q_i^\mu(z)\le N.
$$
Since $q\ge p$, we also have
$$
\sup_{i\geq1}\sum_{j\ge1}Q_i^\mu(z_j)^q\le\sup_{i\geq1}\sum_{j\ge1}Q_i^\mu(z_j)^p\le \mathcal C_p.
$$
It follows from \eqref{berezin-column-domination} that
$$
\widetilde\mu(z)
\le C_r\sum_{i\ge1}a_i(\mu)Q_i^\mu(z).
$$
Using $a_i(\mu)\le a_{m+1}(\mu)$ for $i>m$, we obtain
$$
\sum_{i>m}a_i(\mu)Q_i^\mu(z)\le a_{m+1}(\mu)\sum_{i>m}Q_i^\mu(z)\le Na_{m+1}(\mu).
$$
Hence, we get
$$
\widetilde\mu(z)\le C_r\sum_{i=1}^m a_i(\mu)Q_i^\mu(z)+C_rNa_{m+1}(\mu).
$$
Note that $(x_1+\cdots+x_\ell)^q\le x_1^q+\cdots+x_\ell^q$
for $x_1,\ldots,x_\ell\ge0$. This implies
\begin{align*}
\sum_{j\in F}\widetilde\mu(z_j)^q
&\le
C_r^q\sum_{i=1}^m a_i(\mu)^q
             \sum_{j\in F}Q_i^\mu(z_j)^q
 +(C_rN)^q m a_{m+1}(\mu)^q\\
&\le
C_r^q\mathcal C_p\sum_{i=1}^m a_i(\mu)^q
 +(C_rN)^q\sum_{i=1}^m a_i(\mu)^q.
\end{align*}
Set $D_{p,q}=C_r^q(\mathcal C_p+N^q).$
Taking the supremum over all such $F$, we have
\begin{equation}\label{berezin-partial-local-upper}
\sum_{j=1}^m\beta_j(\mu)^q\le D_{p,q}\sum_{j=1}^m a_j(\mu)^q.
\end{equation}
For the reverse comparison of the local masses and
the Berezin transform,
by \eqref{rearranged-berezin-lower}, we have $ a_j(\mu)\le C_K\beta_j(\mu)$ for $j\ge1.$
Therefore, we obtain
\begin{equation}\label{berezin-partial-local-lower}
\sum_{j=1}^m a_j(\mu)^q
\le C_K^q\sum_{j=1}^m\beta_j(\mu)^q.
\end{equation}
By Corollary 3.4 with $\varepsilon=1$, we have
$$
c_1q^{n+1}\sum_{j=1}^m a_j(\mu)^q
\le\sum_{j=1}^m\lambda_j(T_{\mu})^q
\le \widetilde{L}q^{-n}\sum_{j=1}^m a_j(\mu)^q.
$$
Combining this with \eqref{berezin-partial-local-upper} and \eqref{berezin-partial-local-lower}, we obtain
$$
\frac{c_1q^{n+1}}{D_{p,q}}\sum_{j=1}^m\beta_j(\mu)^q\le\sum_{j=1}^m\lambda_j(T_{\mu})^q\le \widetilde{L}q^{-n}C_K^{q}\sum_{j=1}^m\beta_j(\mu)^q.
$$
Thus, \eqref{berezin-partial-q} holds with
$$
c_{p,q}=\frac{c_1q^{n+1}}{D_{p,q}},\qquad C_{p,q}=\widetilde{L}q^{-n}C_K^{q}.
$$
\end{proof}
\begin{corollary}\label{berezin-schatten}
Let $\mu$ be a positive Borel measure on $\Omega$ such that $T_\mu$ is compact on $A^2(\Omega)$. Then the following equivalences and estimates hold.
\begin{enumerate}
\item[\textup{(1)}]  If $1\le p<+\infty$, then
\begin{equation}\label{berezin-schatten-large}
T_\mu\in S_p \quad\Longleftrightarrow\quad\{\widetilde\mu(z_j)\}_{j\ge1}\in\ell^p\quad\Longleftrightarrow\quad
\widetilde\mu\in L^p(\Omega,d\lambda).
\end{equation}
Moreover, we have
$$
\Tr T_\mu^p\asymp \sum_{j\ge1}\widetilde\mu(z_j)^p\asymp \int_\Omega\widetilde\mu(z)^p\,d\lambda(z).
$$\par
\item[\textup{(2)}] If $0<p<1$ and $\mathcal C_p<+\infty$, then
\begin{equation}\label{berezin-schatten-small}
T_\mu\in S_p\quad\Longleftrightarrow\quad\{\widetilde\mu(z_j)\}_{j\ge1}\in\ell^p.
\end{equation}
In particular, we obtain
$$
\Tr T_\mu^p\asymp \sum_{j\ge1}\widetilde\mu(z_j)^p.
$$
\end{enumerate}
\end{corollary}

\begin{proof}
Set
$$
S_p(\mu)=\sum_{j\ge1}\widetilde\mu(z_j)^p,\qquad I_p(\mu)=\int_\Omega\widetilde\mu(z)^p\,d\lambda(z).
$$
We first show that $S_p(\mu)<+\infty$ implies $T_\mu\in S_p$ for every $0<p<+\infty$. The lower estimate in
\eqref{berezin-local-comparison} gives
$$
\sum_{j\ge1}b_j(\mu)^p\le C_K^pS_p(\mu)<+\infty.
$$
By Corollary~\ref{schatten}, we have $T_\mu\in S_p$.\par
Suppose next that $1\le p<+\infty$ and $T_\mu\in S_p$. Since $h(t)=t^p$ is increasing and convex, by Theorem~\ref{berezin-convex}, we have
\begin{equation}\label{berezin-schatten-discrete-comparison}
\widetilde{B}^{-p}S_p(\mu)\le \Tr T_\mu^p\le \widetilde{B}^pS_p(\mu)
\end{equation}
and
\begin{equation}\label{berezin-schatten-integral-comparison}
I_p(\mu)\le \Tr T_\mu^p\le B_0^p I_p(\mu).
\end{equation}
Thus, $T_\mu\in S_p$ implies $S_p(\mu)<+\infty$ and $I_p(\mu)<+\infty$. It remains to prove that $I_p(\mu)<+\infty$ implies $S_p(\mu)<+\infty$. By \eqref{ballmass}, we have $V:=\sup_{j\ge1}\lambda(D_j)<+\infty$, where $\lambda(D_j)=\int_{D_j}K_{\Omega}(w,w)dv(w)$. By \eqref{berezin-local-comparison}, we obtain
$$
\widetilde\mu(z_j)\le C_r\int_{D_j}\widetilde\mu(z)\,d\lambda(z).
$$
For $p>1$, by H\"older's inequality, we obtain
$$
\left(\int_{D_j}\widetilde\mu(z)\,d\lambda(z)\right)^p\le\lambda(D_j)^{p-1}\int_{D_j}\widetilde\mu(z)^p\,d\lambda(z).
$$
Hence, we get
$$
\widetilde\mu(z_j)^p\le C_r^pV^{p-1}\int_{D_j}\widetilde\mu(z)^p\,d\lambda(z)
$$
for $p\geq1$. Summing over $j$ and using Tonelli's theorem with Lemma~\ref{lattice}, we obtain
\begin{align*}
S_p(\mu)
&\le C_r^pV^{p-1}
\int_\Omega
\left(\sum_{j\ge1}\mathbf1_{D_j}(z)\right)
\widetilde\mu(z)^p\,d\lambda(z)\\
&\le C_r^pV^{p-1}N I_p(\mu).
\end{align*}
Hence, $I_p(\mu)<+\infty$ implies $S_p(\mu)<+\infty$, which in turn implies $T_\mu\in S_p$ by the first
part of the proof. This proves \eqref{berezin-schatten-large}.
Once any of these conditions holds, \eqref{berezin-schatten-discrete-comparison} and \eqref{berezin-schatten-integral-comparison} give all the asserted quantitative estimates.\par
Finally, suppose that $0<p<1$ and $\mathcal C_p<+\infty$. The implication
$$
S_p(\mu)<+\infty\quad\Longrightarrow\quad T_\mu\in S_p
$$
has already been proved. Conversely, suppose that $T_\mu\in S_p$. The function $h(t)=t^p$ is increasing and concave with $h(0)=0$. In particular, we have $h(t)/t^p=1$ for $t>0$.
By Theorem~\ref{berezin-concave}, we obtain
$$
B_p^{-1}S_p(\mu)\le \Tr T_\mu^p\le B_pS_p(\mu).
$$
Hence, $S_p(\mu)<+\infty$. This proves \eqref{berezin-schatten-small} and the remaining comparison.
\end{proof}

\begin{theorem}\label{berezin-decay}
Let $\mu$ be a positive Borel measure on $\Omega$ such that $T_\mu$ is compact on $A^2(\Omega)$, and let $\rho:[1,+\infty)\to(0,+\infty)$ be an increasing function such that $\rho(t)/t^\gamma$ is decreasing for some $\gamma>0$. Suppose that at least one of the following conditions holds:
\begin{enumerate}
\item[\textup{(i)}] $0<\gamma<1$;
\item[\textup{(ii)}] there exists $0<p<1$ such that $\mathcal C_p<\infty$ and $\gamma<1/p$.
\end{enumerate}
Then
\begin{enumerate}
\item[\textup{(1)}] $\lambda_m(T_\mu)=O(\rho(m)^{-1})$ if and only if $\beta_m(\mu)=O(\rho(m)^{-1})$;
\item[\textup{(2)}] $\lambda_m(T_\mu)=o(\rho(m)^{-1})$ if and only if $\beta_m(\mu)=o(\rho(m)^{-1})$;
\item[\textup{(3)}] $\lambda_m(T_\mu)\asymp\rho(m)^{-1}$ if and only if $\beta_m(\mu)\asymp\rho(m)^{-1}$.
\end{enumerate}
\end{theorem}
\begin{proof}

In either case, we can choose $0<q\le1$ with $\gamma q<1$ such that
$$
\widetilde{\delta}_{1}\sum_{j=1}^m\beta_j(\mu)^q\le \sum_{j=1}^m\lambda_j(T_\mu)^q\le \widetilde{\delta}_{2}\sum_{j=1}^m\beta_j(\mu)^q,\qquad m\ge1,
$$
where the positive constants $\widetilde{\delta}_1,\widetilde{\delta}_2$ are independent of $m$ and $\mu$. In fact, under condition \textup{(i)}, take $q=1$ and apply \eqref{berezin-convex-partial} with $h(t)=t$.
Under condition \textup{(ii)}, take $q=p$ and apply Theorem~\ref{berezin-partial-powers} with this exponent.\par
Hence, we will work with two nonnegative decreasing sequences $\{x_j\}_{j\geq1}$ and $\{y_j\}_{j\geq1}$ satisfying
\begin{equation}\label{berezin-decay-sums}
\widetilde{\delta}_{1}\sum_{j=1}^m y_j^q\le \sum_{j=1}^m x_j^q\le \widetilde{\delta}_{2}\sum_{j=1}^m y_j^q,
\qquad m\ge1,
\end{equation}
where $\widetilde{\delta}_1,\widetilde{\delta}_2$ are independent of $m$ and $\mu$. For each of the assertions \textup{(1)}-\textup{(3)}, we prove the implication from $\{y_j\}_{j\geq1}$ to $\{x_j\}_{j\geq1}$. Since
$$
\widetilde{\delta}_{2}^{-1}\sum_{j=1}^m x_j^q\le \sum_{j=1}^m y_j^q\leq \widetilde{\delta}_1^{-1}\sum_{j=1}^m x_j^q,
$$
the reverse implication follows by interchanging the sequences. We first record the estimates for $\rho$ that will
be used below. For integers $1\le j\le m$, the monotonicity of $\rho(t)/t^\gamma$ implies
\begin{equation}\label{groth}
\frac{\rho(j)}{j^\gamma}\ge \frac{\rho(m)}{m^\gamma}.
\end{equation}
Then we have
$$
\rho(j)^{-q}\le \frac{m^{\gamma q}}{\rho(m)^qj^{\gamma q}},\qquad j\le m.
$$
Since $\gamma q<1$, we have
$$
\sum_{j=1}^m j^{-\gamma q}\le 1+\int_1^m t^{-\gamma q}\,dt\le \frac{m^{1-\gamma q}}{1-\gamma q}.
$$
Together with the monotonicity of $\rho$, it yields
\begin{equation}\label{berezin-decay-rho-sum}
\frac{m}{\rho(m)^q}\le \sum_{j=1}^m\rho(j)^{-q}\le \frac{1}{1-\gamma q}\frac{m}{\rho(m)^q}.
\end{equation}
Taking $j=1$ in (\ref{groth}), we also get
\begin{equation}\label{berezin-decay-rho-growth}
\rho(m)\le \rho(1)m^\gamma,\qquad\frac{\rho(m)^q}{m}\le \rho(1)^q m^{\gamma q-1}\to0\quad(m\to+\infty).
\end{equation}\par
To prove \textup{(1)}, suppose that $y_j=O(\rho(j)^{-1})$. Then we may choose $\widetilde{M}_1>0$
such that
$$
y_j\le \frac{\widetilde{M}_1}{\rho(j)},\qquad j\ge1.
$$
Using the monotonicity of $\{x_j\}_{j\geq1}$, \eqref{berezin-decay-sums} and \eqref{berezin-decay-rho-sum}, we obtain
$$
mx_m^q\le \sum_{j=1}^m x_j^q\le \widetilde{\delta}_2\sum_{j=1}^m y_j^q\le \widetilde{\delta}_2\widetilde{M}_1^q\sum_{j=1}^m\rho(j)^{-q}\le \frac{\widetilde{\delta}_2\widetilde{M}_1^q}{1-\gamma q}\frac{m}{\rho(m)^q}.
$$
Hence, we get
$$
x_m\le\left(\frac{\widetilde{\delta}_2}{1-\gamma q}\right)^{1/q}\frac{\widetilde{M}_1}{\rho(m)},
$$
which proves the required implication.\par
For \textup{(2)}, suppose that $y_j=o(\rho(j)^{-1})$. For given $\delta>0$, there exists an integer $J\ge1$ such that
$y_j\le \frac{\delta}{\rho(j)}$ for any $j>J.$
Hence, for $m>J$, we have
\begin{align*}
mx_m^q\le \widetilde{\delta}_2\sum_{j=1}^m y_j^q\le \widetilde{\delta}_2\sum_{j=1}^J y_j^q+\widetilde{\delta}_2\delta^q\sum_{j=J+1}^m\rho(j)^{-q}\le \widetilde{\delta}_2\sum_{j=1}^J y_j^q
+\frac{\widetilde{\delta}_2\delta^q}{1-\gamma q}\frac{m}{\rho(m)^q}.
\end{align*}
Multiplying by $\rho(m)^q/m$, it implies
$$
\bigl(\rho(m)x_m\bigr)^q\le \widetilde{\delta}_2\frac{\rho(m)^q}{m}\sum_{j=1}^J y_j^q+\frac{\widetilde{\delta}_2\delta^q}{1-\gamma q}.
$$
Moreover, by
\eqref{berezin-decay-rho-growth}, we obtain
$$
\limsup_{m\to\infty}\bigl(\rho(m)x_m\bigr)^q\le \frac{\widetilde{\delta}_2\delta^q}{1-\gamma q}.
$$
Letting $\delta\to0$, it proves $x_m=o(\rho(m)^{-1})$.\par
Finally, to prove \textup{(3)}, suppose that
$y_j\asymp\rho(j)^{-1}$.
There exist $\widetilde{d},\widetilde{D}>0$ and an integer $J\ge1$ such that
$$
\frac{\widetilde{d}}{\rho(j)}\le y_j\le \frac{\widetilde{D}}{\rho(j)},\qquad j\ge J.
$$
The argument in \textup{(1)} already gives $x_m\lesssim\rho(m)^{-1}.$ It remains to prove the lower estimate. For $m\ge2J$, the lower estimate for $y_j$ and
the monotonicity of $\rho$ imply
$$
\sum_{j=1}^m y_j^q
\ge \widetilde{d}^q\sum_{j=J}^m\rho(j)^{-q}
\ge \widetilde{d}^q\frac{m-J+1}{\rho(m)^q}
\ge \frac{\widetilde{d}^q}{2}\frac{m}{\rho(m)^q}.
$$
Together with \eqref{berezin-decay-sums}, we have
\begin{equation}\label{cw13}
\sum_{j=1}^m x_j^q\ge \widetilde{\delta_1}\sum_{j=1}^m y_j^q\geq \widetilde{\delta}_3\frac{m}{\rho(m)^q},\qquad m\ge2J,
\end{equation}
with $\widetilde{\delta}_3=\widetilde{\delta}_1\frac{\widetilde{d}^q}{2}>0$. On the other hand, enlarging $\widetilde{D}$ to cover the initial terms and applying \eqref{berezin-decay-sums} and \eqref{berezin-decay-rho-sum}, we obtain $\widetilde{\delta}_4>0$ such that
\begin{equation}\label{cw14}
\sum_{j=1}^m x_j^q\le \widetilde{\delta}_4\frac{m}{\rho(m)^q},\qquad m\ge1.
\end{equation}
Since $1-\gamma q>0$, we may fix an integer $\widetilde{A}\ge2$
such that
$$
\widetilde{\delta}_3\widetilde{A}^{1-\gamma q}>\widetilde{\delta}_4.
$$
Since $\rho(t)/t^\gamma$ is decreasing, we have
$$
\rho(\widetilde{A}m)\le \widetilde{A}^\gamma\rho(m).
$$
It follows from (\ref{cw13}) and (\ref{cw14}) that  for $m\ge2J$,
\begin{equation}\label{cw12}
\sum_{j=m+1}^{\widetilde{A}m}x_j^q=\sum_{j=1}^{\widetilde{A}m}x_j^q-\sum_{j=1}^m x_j^q\ge \widetilde{\delta}_3\frac{\widetilde{A}m}{\rho(\widetilde{A}m)^q}-\widetilde{\delta}_4\frac{m}{\rho(m)^q}\ge
\bigl(\widetilde{\delta}_3\widetilde{A}^{1-\gamma q}-\widetilde{\delta}_4\bigr)\frac{m}{\rho(m)^q}.
\end{equation}
Since $\{x_j\}_{j\geq1}$ is decreasing, we get
$$
\sum_{j=m+1}^{\widetilde{A}m}x_j^q\le (\widetilde{A}-1)mx_m^q.
$$
Combining this with (\ref{cw12}), we obtain
$$
x_m\ge\left(\frac{\widetilde{\delta}_3\widetilde{A}^{1-\gamma q}-\widetilde{\delta}_4}{\widetilde{A}-1}\right)^{1/q}\frac{1}{\rho(m)},\qquad m\ge2J.
$$
Together with the upper estimate, it proves $x_m\asymp\rho(m)^{-1}$.

Applying the three implications first to
$$
(x_j,y_j)
=(\lambda_j(T_\mu),\beta_j(\mu))
$$
and then to the reversed pair proves
\textup{(1)}--\textup{(3)}.
\end{proof}

Theorems~\ref{ou2} and~\ref{ou1} now follow directly from Theorem~\ref{berezin-decay}. Indeed, condition~\textup{(i)} gives Theorem~\ref{ou2}, while condition~\textup{(ii)}, with $\gamma=\beta$, gives Theorem~~\ref{ou1}. The following example gives the precise range of the kernel summability condition on the unit ball.

\begin{proposition}\label{berezin-ball-threshold}
For the unweighted Bergman space on $\Omega=\mathbb B_n$
and any fixed lattice as above, we have
\begin{equation}\label{ball-column-threshold}
\mathcal C_p<\infty
\quad\Longleftrightarrow\quad
p>\frac{n}{n+1},
\qquad p>0.
\end{equation}
\end{proposition}

\begin{proof}
The Bergman kernel and the associated invariant measure are given by
$$
K_{\mathbb B_n}(z,w)=\frac{n!}{\pi^n}(1-\langle z,w\rangle)^{-(n+1)},\qquad d\lambda(z)=\frac{n!}{\pi^n}(1-|z|^2)^{-(n+1)}\,dv(z).
$$
For $a\in\mathbb B_n$, let $\varphi_a$ be an involutive automorphism interchanging $0$ and $a$, and set
$$
G_a(z)=1-|\varphi_a(z)|^2.
$$
The Bergman distance and $d\lambda$ are invariant under automorphisms. Since Bergman balls centered at the origin are Euclidean balls centered at the origin, we have
$$
\varphi_{z_i}(D_i^*)=s\mathbb B_n
$$
for a fixed $s\in(0,1)$ independent of $i$. By the transformation rule for the normalized Bergman kernel and a change of variables, we obtain
$$
Q_i(z)=\int_{s\mathbb B_n}|k_{\varphi_{z_i}(z)}(u)|^2\,dv(u).
$$
Since
$$
|k_\zeta(u)|^2=\frac{n!}{\pi^n}\frac{(1-|\zeta|^2)^{n+1}}{|1-\langle u,\zeta\rangle|^{2(n+1)}}, \qquad 1-s\le |1-\langle u,\zeta\rangle|\le1+s
$$
for $|u|<s$, we obtain
\begin{equation}\label{ball-column-shape}
Q_i(z)\asymp G_{z_i}(z)^{n+1},
\end{equation}
with constants independent of $i$ and $z$.\par
For $a\in\mathbb{B}_n$ and $z\in D_j$, set
$$
u=\varphi_{z_j}(z),\qquad b=\varphi_{z_j}(a).
$$
Then $|u|<t$ for a fixed $t\in(0,1)$ determined by $r$. Invariance of the pseudohyperbolic distance and the identity
$$
1-|\varphi_b(u)|^2=\frac{(1-|b|^2)(1-|u|^2)}{|1-\langle u,b\rangle|^2}
$$
give
$$
\frac{G_a(z)}{G_a(z_j)}=\frac{1-|u|^2}{|1-\langle u,b\rangle|^2}.
$$
Hence, we have
$$
\frac{1-t^2}{(1+t)^2}\le\frac{G_a(z)}{G_a(z_j)}\le\frac{1}{(1-t)^2},\qquad z\in D_j,
$$
uniformly in $a$ and $j$. Note that each $D_j$ has the same finite positive $\lambda$-volume. Therefore, for every $\sigma>0$,
$$
\int_{D_j}G_a(z)^\sigma\,d\lambda(z)\asymp G_a(z_j)^\sigma.
$$
Summing over $j$ and using Lemma~\ref{lattice}, we obtain
\begin{equation}\label{ball-sampling-integral}
\sum_{j\ge1}G_a(z_j)^\sigma
\asymp
\int_{\mathbb B_n}G_a(z)^\sigma\,d\lambda(z),
\end{equation}
with constants independent of $a$. Combining \eqref{ball-column-shape} and \eqref{ball-sampling-integral}, we have
$$
\begin{aligned}
\sum_{j\ge1}Q_i(z_j)^p
&\asymp\int_{\mathbb B_n}G_{z_i}(z)^{p(n+1)}\,d\lambda(z)\\
&=\frac{n!}{\pi^n}\int_{\mathbb B_n}(1-|z|^2)^{(n+1)(p-1)}\,dv(z)\\&=n\int_0^1x^{n-1}(1-x)^{(n+1)(p-1)}\,dx.
\end{aligned}
$$
The last integral is finite precisely when
$$
p>n/(n+1).
$$
Since the comparison constants are independent of $i$, this proves \eqref{ball-column-threshold}.
\end{proof}

\medskip
\noindent\textbf{Acknowledgments.}  Wei Chen is supported by the National Natural Science Foundation of China (No.~12601143) and Zhejiang Provincial Natural Science Foundation of China (No.~LQN25A010015). Xiaomin Tang is supported by Zhejiang Provincial Natural Science Foundation of China (No.~LZ24A010004).\\

\end{document}